\documentclass[11pt]{article}
\usepackage[margin=1in]{geometry}
\usepackage{amsmath,amssymb,amsthm,mathtools}
\usepackage{stmaryrd}
\usepackage{tikz}
\usepackage{pgfplots}
\pgfplotsset{compat=1.18}
\usetikzlibrary{calc,positioning,arrows.meta,shapes.geometric,fit,backgrounds,decorations.pathreplacing}
\usepackage{xcolor}
\usepackage{enumitem}
\usepackage{booktabs}
\usepackage{array}
\usepackage{listings}
\usepackage{cite}
\usepackage[colorlinks=true,linkcolor=blue!50!black,citecolor=blue!50!black,urlcolor=blue!50!black]{hyperref}

\newtheorem{theorem}{Theorem}
\newtheorem{proposition}[theorem]{Proposition}
\newtheorem{lemma}[theorem]{Lemma}
\newtheorem{claim}[theorem]{Claim}

\theoremstyle{remark}

\newif\ifshowuniformity
\showuniformityfalse
\DeclareRobustCommand{\hg}[2][]{\ifshowuniformity#2^{3#1}\else\if\relax\detokenize{#1}\relax#2\else#2^{#1}\fi\fi}
\newcommand{\C}{\hg{C_5}}
\newcommand{\cut}{\operatorname{cut}}
\newcommand{\pil}{\pi_{\ell_2}}
\newcommand{\eps}{\varepsilon}
\newcommand{\unl}[2]{[\![#1]\!]_{#2}}
\newcommand{\Stwo}{S_2}
\newcommand{\Lam}{\Lambda}
\newcommand{\co}{\mathrm{co}_2}

\definecolor{Scol}{RGB}{52,120,198}
\definecolor{Tcol}{RGB}{230,130,30}
\definecolor{e1}{RGB}{200,60,60}
\definecolor{e2}{RGB}{60,150,80}
\definecolor{e3}{RGB}{60,90,200}
\definecolor{e4}{RGB}{170,90,190}
\definecolor{e5}{RGB}{220,150,20}

\tikzset{
  vtx/.style={circle,fill=black,inner sep=1.6pt},
  svtx/.style={circle,draw=black,fill=Scol,inner sep=2.2pt},
  tvtx/.style={circle,draw=black,fill=Tcol,inner sep=2.2pt},
  rvtx/.style={rectangle,draw=black,fill=white,inner sep=2.4pt},
  lab/.style={font=\small},
  hyperedge/.style={fill=black!15,draw=black!65,line width=0.5pt},
  labeled_vertex/.style={rectangle,draw=black,fill=white,inner sep=0pt,minimum size=2.6mm},
  lv1/.style={labeled_vertex,label={[font=\tiny,inner sep=0pt]center:$1$}},
  lv2/.style={labeled_vertex,label={[font=\tiny,inner sep=0pt]center:$2$}},
  sroot/.style={labeled_vertex,fill=Scol!45,label={[font=\tiny,inner sep=0pt]center:$1$}},
  troot/.style={labeled_vertex,fill=Tcol!55,label={[font=\tiny,inner sep=0pt]center:$1$}},
}
\newcommand{\vc}[1]{\vcenter{\hbox{#1}}}
\newcommand{\tfl}[4]{\vc{\begin{tikzpicture}[scale=0.42]
  \coordinate (1) at (0,0); \coordinate (2) at (1,0); \coordinate (3) at (0.5,0.95);
  \if e#4\draw[hyperedge] (1) to[out=40,in=130] (2) to[out=120,in=280] (3) to[out=260,in=50] (1);\fi
  \node[#1] at (1) {}; \node[#2] at (2) {}; \node[#3] at (3) {};
\end{tikzpicture}}}
\newcommand{\hyp}[3]{\draw[hyperedge] (#1) to[bend left=15] (#2) to[bend left=15] (#3) to[bend left=15] (#1);}
\newcommand{\regfl}[1]{\vc{\begin{tikzpicture}[scale=0.66]
  \coordinate (x) at (0,0.3); \coordinate (u) at (1.8,0.3); \coordinate (a) at (0.9,-0.3); \coordinate (v) at (0.9,1.3);
  \if x#1\hyp{x}{a}{v}\fi
  \if u#1\hyp{u}{v}{a}\fi
  \node[lv1] at (x) {}; \node[lv2] at (u) {}; \node[vtx] at (v) {}; \node[vtx] at (a) {};
\end{tikzpicture}}}
\newcommand{\fourfl}[1]{\vc{\begin{tikzpicture}[scale=0.4]
  \foreach \i in {1,2,3,4}{\draw (90*\i-45:1.5) coordinate(\i);}
  \foreach \r in {#1}{\begin{scope}[rotate=\r]
    \draw[hyperedge] (0:1.5) to[out=140,in=275,looseness=1.2] (90:1.5) to[out=265,in=40,looseness=1.2] (180:1.5)
      to[out=35,in=145,looseness=1.2] (0:1.5);
  \end{scope}}
  \foreach \i in {1,2,3,4}{\node[vtx] at (\i) {};}
\end{tikzpicture}}}
\newcommand{\stwofl}{\vc{\begin{tikzpicture}[scale=0.85]
  \draw (0,0) coordinate(1) (1,0) coordinate(2) (1,1) coordinate(3) (0,1) coordinate(4);
  \draw[hyperedge] (1) to[out=30,in=90] (2) to[out=100,in=260] (3) to[out=260,in=30] (1);
  \draw[hyperedge] (1) to[out=90,in=150] (2) to[out=150,in=280] (4) to[out=280,in=90] (1);
  \foreach \i in {1,2,3,4}{\node[vtx] at (\i) {};}
\end{tikzpicture}}}
\newcommand{\rootedge}{\vc{\begin{tikzpicture}[scale=0.62]
  \coordinate (1) at (0,0); \coordinate (2) at (1,0); \coordinate (3) at (0.5,0.95);
  \draw[hyperedge] (1) to[out=40,in=130] (2) to[out=120,in=280] (3) to[out=260,in=50] (1);
  \node[lv1] at (1) {}; \node[lv2] at (2) {}; \node[vtx] at (3) {};
\end{tikzpicture}}}
\newcommand{\hedge}[4][gray]{%
  \begin{scope}[transparency group,opacity=0.33]
    \filldraw[#1,line width=10pt,line join=round] (#2.center)--(#3.center)--(#4.center)--cycle;
  \end{scope}}
\newcommand{\nedge}[4][black]{%
  \draw[#1,dashed,line width=0.9pt,rounded corners=2pt] (#2.center)--(#3.center)--(#4.center)--cycle;}

\title{The codegree-squared density of tight cycles}
\author{
Michal Dvo\v{r}\'ak\thanks{Department of Theoretical Computer Science, Faculty of Information Technology, Czech Technical University in Prague, Th\'akurova 9, Prague, 160 00, Czech Republic. E-mail: {\tt michal.dvorak@fit.cvut.cz}. The author acknowledges the support of the Grant Agency of the Czech Technical University in Prague, grant No. SGS23/205/OHK3/3T/18.
}
\and
Bernard Lidick\'{y}\thanks{Department of Mathematics, Iowa State University, Ames, IA. E-mail: {\tt lidicky@iastate.edu}. Research of this author is supported in part by NSF FRG DMS-2152490 and DMS-2554129, the Simons Foundation TSM-00013439 and Scott Hanna Professorship.
}
\and
Florian Pfender\thanks{Department of Mathematical and Statistical Sciences, University of Colorado Denver, Denver, CO. E-mail:
{\tt Florian.Pfender@ucdenver.edu}. Research is partially supported by NSF DMS-2152498 and  DMS-2554130.}
\and
Jan Volec\thanks{Department of Theoretical Computer Science, Faculty of Information Technology, Czech Technical University in Prague, Th\'akurova 9, Prague, 160 00, Czech Republic. E-mail: {\tt jan@ucw.cz}.
Research of this author was supported by the grant
23-06815M of the Grant Agency of the Czech Republic.
}
}
\date{\today}

\begin{document}
\maketitle

\begin{abstract}
The codegree-squared density $\pil(\mathcal F)$ of a family $\mathcal F$ of $3$-graphs is the limit of the maximum of
$\sum_p d(p)^2/\big(\binom n2(n-2)^2\big)$ over $\mathcal F$-free $3$-graphs on $n$ vertices, where $d(p)$ is the
codegree of the pair $p$. We show that the tight $5$-cycle $C_5^3$ has
$\pil(C_5^3)=\max_{0<x<1}x^2(1-x^2)/(1-(1-x)^4)=0.2519408\ldots$, and that every tight cycle $C_\ell^3$ with $\ell\ge5$
not divisible by $3$ has the same codegree-squared density. This completes the determination of the codegree-squared
density of tight cycles. We also show that $\pil(\{K_4^{3-},C_5^3\})=\frac1{13}$, which confirms a conjecture of Balogh,
Clemen and Lidick\'y, and we reprove Graham's theorem that the Turán density of $C_5^3$ is $2\sqrt3-3$. The proofs are
computer-assisted, with exact flag-algebra certificates.
\end{abstract}

\section{Introduction}\label{sec:intro}

For a family $\mathcal F$ of $3$-graphs, the \emph{Turán density} $\pi(\mathcal F)$ is the limit, as $n\to\infty$, of
the maximum edge density of an $\mathcal F$-free $3$-graph on $n$ vertices. Turán~\cite{Turan41} determined the
extremal graphs without a complete graph and raised the same question for hypergraphs; his conjecture
$\pi(K_4^3)=\frac59$ for the complete $3$-graph $K_4^3$ on four vertices is still open, and the Turán density is known for only a few $3$-graphs (see the surveys of
Keevash~\cite{Keevash11} and of Balogh, Clemen and Lidick\'y~\cite{BCLsurvey}).
\ifshowuniformity\else All hypergraphs in this paper are $3$-graphs, and from now on we suppress the superscript $3$; for
example, we write $K_4$ for $K_4^3$. \fi
Several of the known upper bounds come
from Razborov's flag algebras~\cite{flagsRaz}, which turn a bound on the densities of small configurations into a
semidefinite program.

Several variants of the Turán density measure the size of a $3$-graph through its \emph{codegrees}: the codegree of
a pair $p$ of vertices is $d(p)=|\{z:\ p\cup\{z\}\in H\}|$. Mubayi and Zhao~\cite{MubayiZhao07} introduced the
codegree density, which maximizes the minimum codegree. Balogh, Clemen and Lidick\'y~\cite{BalCleLidmain} introduced
the \emph{codegree-squared sum} $\co(H)=\sum_pd(p)^2$, the square of the $\ell_2$-norm of the codegree vector, and the
\emph{codegree-squared density} (or \emph{$\ell_2$-norm Turán density})
\[
  \pil(\mathcal F)=\lim_{n\to\infty}\frac{\max_H\co(H)}{\binom n2(n-2)^2},
\]
where the maximum is taken over $\mathcal F$-free $3$-graphs $H$ on $n$ vertices. The codegree-squared density satisfies $\pil\le\pi$~\cite{BalCleLidmain}. The $\ell_2$-norm
rewards concentrating the edges on few pairs, and the codegree-squared density is sometimes easier to determine than the Turán density:
Balogh, Clemen and Lidick\'y~\cite{BalCleLidmain} proved $\pil(\hg{K_4})=\frac13$, while the exact value of $\pi(\hg{K_4})$ remains open. Their
survey~\cite{BCLsurvey} collects what is known. The codegree-squared density is denoted by $\sigma$
in~\cite{BalCleLidmain,BCLsurvey}, and some papers, such as~\cite{BodnarDengHouLiuZhao2025}, normalize by $n^4$
instead of $\binom n2(n-2)^2$, which halves all values.

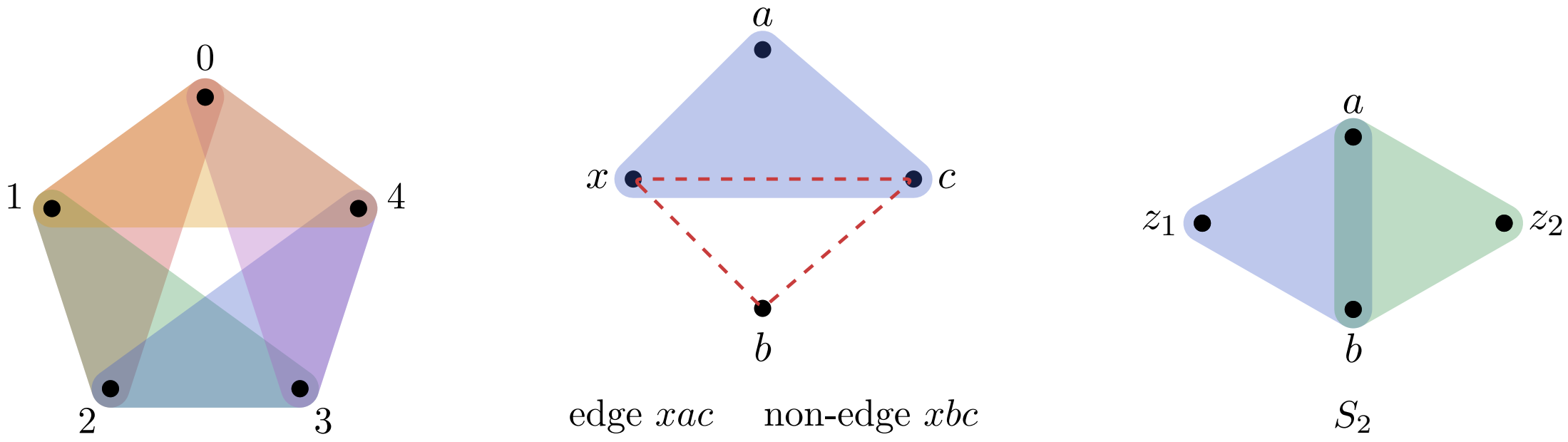
\begin{figure}[ht]
\centering
\begin{tikzpicture}[scale=1.15]
  \foreach \i in {0,...,4} \node[vtx] (v\i) at ({90+72*\i}:1.3) {};
  \foreach \i in {0,...,4} \node[lab] at ({90+72*\i}:1.62) {$\i$};
  \hedge[e1]{v0}{v1}{v2}\hedge[e2]{v1}{v2}{v3}\hedge[e3]{v2}{v3}{v4}\hedge[e4]{v3}{v4}{v0}\hedge[e5]{v4}{v0}{v1}
  \foreach \i in {0,...,4} \node[vtx] at (v\i) {};
\end{tikzpicture}
\hspace{1cm}
\begin{tikzpicture}[scale=1.0]
  \node[vtx,label=left:$x$] (x) at (0,0) {};
  \node[vtx,label=above:$a$] (a) at (1.2,1.2) {};
  \node[vtx,label=below:$b$] (b) at (1.2,-1.2) {};
  \node[vtx,label=right:$c$] (c) at (2.6,0) {};
  \hedge[e3]{x}{a}{c}
  \nedge[e1]{x}{b}{c}
  \node[lab,align=left] at (1.3,-2.2) {edge $xac$ \quad non-edge $xbc$};
\end{tikzpicture}
\hspace{1cm}
\begin{tikzpicture}[scale=1.0]
  \node[vtx,label=above:$a$] (a) at (0,1.3) {};
  \node[vtx,label=below:$b$] (b) at (0,-0.3) {};
  \node[vtx,label=left:$z_1$] (z1) at (-1.4,0.5) {};
  \node[vtx,label=right:$z_2$] (z2) at (1.4,0.5) {};
  \hedge[e3]{a}{b}{z1}\hedge[e2]{a}{b}{z2}
  \foreach \p in {a,b,z1,z2} \node[vtx] at (\p) {};
  \node[lab,align=center] at (0,-1.3) {$\Stwo$};
\end{tikzpicture}
\caption{Left: the tight $5$-cycle $\C$ on $\mathbb Z_5$;
Middle: the drawing conventions for an edge (filled) and an absent triple (dashed).
Right: the $3$-graph $\Stwo$ of two edges sharing the pair $ab$; a pair of codegree $d$ lies in $\binom d2$ copies of it.}
\label{fig:c5}
\end{figure}

\paragraph{Tight cycles.} The \emph{tight cycle} $\hg{C_\ell}=(v_1,\dots,v_\ell)$ has vertices $v_1,\dots,v_\ell$ and edges
$v_jv_{j+1}v_{j+2}$ in cyclic order, indices modulo $\ell$ (see Figure~\ref{fig:c5}). Note that the cycle $\hg{C_4}$ is the complete $3$-graph $\hg{K_4}$.
Mubayi and R\"odl~\cite{F32Mubayi} gave a recursive $\C$-free construction whose
edge density tends to $2\sqrt3-3=0.4641016\ldots$ (Section~\ref{sec:frame}, Figure~\ref{fig:construction}). The
conjecture that this is optimal, $\pi(\C)=2\sqrt3-3$, is usually attributed to Mubayi and R\"odl and is stated
explicitly in~\cite[Conjecture~7]{MPSquestions}. Razborov~\cite{RazbarovK43} showed $\pi(\C)<0.4683$
with flag algebras, and Lidick\'y and Volec~\cite{LPSDPsolver} improved this bound to $0.465031$. Kam\v{c}ev, Letzter
and Pokrovskiy~\cite{KLPcycles} determined the Turán density of tight cycles of all sufficiently large lengths not
divisible by $3$. Bodn\'ar, Le\'on, Liu and Pikhurko~\cite{bodnar2025turandensityshorttight} did so for every length
$\ell\ge7$ not divisible by $3$ and for the pair $\{\hg{K_4},\C\}$, with a partition method that reduces the problem to
two flag-algebra estimates; they also proved the corresponding stability results. Graham~\cite{GrahamC5} recently carried out this method for $\C$ itself and proved the
conjecture (Theorem~\ref{thm:pi} below). For the tight cycle minus an edge $\hg[-]{C_\ell}$ (where $\hg[-]{K_4}=\hg[-]{C_4}$), Balogh and Luo~\cite{BaloghLuo} proved
$\pi(\hg[-]{C_\ell})=\frac14$ for all sufficiently large $\ell$ not divisible by $3$, and Lidick\'y, Mattes and
Pfender~\cite{BernardFlo} proved $\pi(\hg[-]{C_\ell})=\frac14$
for all $\ell\ge5$ not divisible by $3$ (for $\ell=5$ also Bodn\'ar, Le\'on, Liu and Pikhurko~\cite{OlegXizhi}). Bodn\'ar, Deng, Hou, Liu and Zhao~\cite{BodnarDengHouLiuZhao2025}
extended the partition method to the $\ell_2$-norm and proved $\pil(\hg[-]{C_\ell})=\frac1{13}$ for $\ell\ge 5$ not divisible by $3$, together with a stability result. As for $\hg{C_4}=\hg{K_4}$, the length $4$ is exceptional: $\pi(\hg[-]{C_4})$ and $\pil(\hg[-]{C_4})$ are conjectured to differ from $\frac14$ and $\frac1{13}$.
Our theorems determine
densities only; we do not address stability.

\paragraph{Results.} For $\C$, the Mubayi--R\"odl construction with a different part size gives
$\pil(\C)\ge0.25194$~\cite{F32Mubayi}, and flag algebras on $6$ vertices give $\pil(\C)\le0.25311$~\cite{BCLsurvey}. Our main result
determines $\pil(\C)$.

\begin{theorem}\label{thm:sigma}
  \[
    \pil(\C)=\pil^*:=\max_{0<x<1}\frac{x^2(1-x^2)}{1-(1-x)^4}=0.2519408\ldots,
  \]
  the unique positive real root of $4y^4-12y^3+86y^2-17y-1$. The maximum is attained at the unique positive real root
  $x^*=0.7002189\ldots$ of $2x^4-7x^3+8x^2-2$. 
\end{theorem}

The value $\pil^*$ is attained by the Mubayi--R\"odl construction with part size $x^*$ instead of
$\frac{3-\sqrt3}2$ (Figure~\ref{fig:construction}), so the extremal constructions of $\hg{C_5}$-free $3$-graphs for the two norms differ. Our proof follows the ideas in Graham's paper and can also be used to
give an alternative exposition for the value of $\pi(\C)$. We include both because the two proofs differ only in a few places (see Table~\ref{tab:diff}).

\begin{theorem}[Graham~\cite{GrahamC5}]\label{thm:pi}
  \begin{equation}\label{eq:pi}
    \pi(\C)=2\sqrt3-3
  \end{equation}
\end{theorem}

Independently of the part size, the construction 
contains no tight cycle whose length is not divisible by $3$ (Lemma~\ref{lem:nohom}), and the value
$\pil^*$ extends to all such lengths $\ell\ge5$. The tight $7$-cycle needs a separate argument, and we also prove
the following theorem. Let
\[
  H_5=\{123,124,125,134,235\}\qquad\text{and}\qquad F_2=\{123,124,134,235,246,256\}.
\]

\begin{theorem}\label{thm:c7}
$\pil(\hg{C_7})=\pil(\{\hg{K_4},H_5,F_2\})=\pil^*$.
\end{theorem}

Together with Theorem~\ref{thm:sigma} and a blow-up argument for $\ell\ge8$, this gives the following.

\begin{theorem}\label{thm:cycles}
For every $\ell\ge5$ that is not divisible by $3$, $\pil(\hg{C_\ell})=\pil^*$.
\end{theorem}

For cycles whose length is divisible by $3$, $\pil(\hg{C_\ell})=0$, since they are $3$-partite, so their Turán density
is $0$; and $\pil(\hg{C_4})=\pil(\hg{K_4})=\frac13$~\cite{BalCleLidmain}. So Theorem~\ref{thm:cycles} completes the
determination of $\pil$ for all tight cycles. For the Turán density, all lengths but $\ell=4$ are settled as well:
$\pi(\hg{C_\ell})=2\sqrt3-3$ for every $\ell\ge5$ not divisible by $3$, by Theorem~\ref{thm:pi}
and~\cite{bodnar2025turandensityshorttight}.

Falgas-Ravry and Vaughan~\cite{FRV}
conjectured $\pi(\{\hg[-]{K_4},\C\})=\frac14$, and Balogh, Clemen and Lidick\'y~\cite{BCLsurvey} conjectured
$\pil(\{\hg[-]{K_4},\C\})=\frac1{13}$; in both cases the iterated blow-up of an edge gives the lower bound. We prove the
second conjecture.

\begin{theorem}\label{thm:k4m}
$\pil(\{\hg[-]{K_4},\C\})=\frac1{13}$.
\end{theorem}

\subsection{Partition methods for recursive constructions}
When an extremal construction is recursive, flag-algebra computations typically fail to find sharp bounds. In many recursive constructions, the adjacency pattern of some frequent subgraph determines a partition of the vertex set, where all edges at the top level of the construction are determined by the partition. In~\cite{RainbowTri17}, the last three authors of this paper together with their co-authors developed a partition method for such constructions, which was then further developed and applied in 
multiple other papers~\cite{5cyclesBerFlo,SimilarTriangles,C5fractalizer,4tournaments,NetGraph,BernardFlo,OlegXizhi,bodnar2025turandensityshorttight,BodnarDengHouLiuZhao2025,GrahamC5}. 

The method works in two steps. In the first step, one shows that there is a reasonably good partition similar to the conjectured construction in any extremal instance. For this, one runs a flag-algebra calculation to show that on average, a randomly chosen copy of the frequent subgraph mentioned above yields such a partition. In the second step one chooses a partition closest to the conjectured construction, which is at least as good as the partition guaranteed by the first step. Using local manipulations or other stability methods, one then shows that this best partition must perfectly agree with the conjectured construction on the top level, and optimality of the recursive construction then follows by recursion on the levels.

The first applications of the method used local manipulations (e.g.,\ addition and/or deletion of single edges) in the second step. Only recently (first in \cite{4tournaments}, then in~\cite{BernardFlo,OlegXizhi,bodnar2025turandensityshorttight,BodnarDengHouLiuZhao2025}), flag-algebra computations have also helped in the second step by codifying the partition itself in the flag algebras.

\subsection{Outline of the proof}\label{sec:outline}

\paragraph{One proof for both norms.} We prove Theorems~\ref{thm:sigma} and~\ref{thm:pi} at once. Let $F$ be either a
single edge $E$ or $\Stwo$ --- the $3$-graph on $\{1,2,3,4\}$ with edges $123,124$ --- and write $\Lam_F(H)$ for the number of copies of $F$ in $H$. Edges naturally count towards $\pi$.
Similarly, copies of $\Stwo$ towards $\pil$, since $\co(H)=2\Lam_{\Stwo}(H)+3|H|$.
The steps that are listed in Table~\ref{tab:diff} are those that depend on $F$.

\paragraph{Comparing with the top level.} The Mubayi--R\"odl construction takes an $n$-vertex set and partitions it into $D\cup T$ where $|D|\approx xn$ for some $x\in(0,1)$, adds all triples with two vertices in $D$ and one in $T$ and repeats the construction inside $T$. We follow the
set-up of the partition method in~\cite{bodnar2025turandensityshorttight}. We take an extremal $\C$-free $H$ and a set $S$ that
maximizes the number of edges with two vertices in $S$ and one in $T=V(H)\setminus S$, and compare $H$ with the
complete pattern $K(S,T)$ of such triples. The copies of $F$ in $H$ are those in $K(S,T)$, minus those that miss an edge of the pattern, plus those that use an extra edge (neither in the pattern nor inside $T$),
plus those inside $T$ (Lemma~\ref{lem:split}). Let $k=|V(F)|$, and let $\mathrm{ex}_F(m)$ be the maximum of $\Lam_F$ over $\C$-free $3$-graphs on $m$ vertices. If the extra copies are, up to $o(n^k)$, no more than the missing ones
(Proposition~\ref{prop:B}), then $\Lam_F(H)\le\Lam_F(K(S,T))+\mathrm{ex}_F(|T|)+o(n^k)$, and a one-variable
inequality, which holds because the construction is optimized over its part size, closes the recursion. All arguments showing the top-level structure of the extremal construction are in rational arithmetic. The irrational optimum is a consequence of this last optimization.

\paragraph{The two estimates.}  Both steps of the partition method rely on flag-algebra computations on $6$ vertices with rational thresholds.
First, we show that
there exists a reasonably good partition (Proposition~\ref{prop:A}): a set chosen at random with a distribution depending on the adjacency pattern of a random edge
 has in expectation at least $\frac25\binom n3$ edges with exactly two vertices in the set. Then, we use the extremality of $S$ in Proposition~\ref{prop:B}. We color $S$ and $T$ in the flag algebra set-up to control the density of extra minus missing copies of $F$, subject to %
the bound from the first step; the maximum is $0$. 

\paragraph{The obstacle.} One obstacle in the proof strategy is that there is no homomorphism from $\C$ to $\hg{K_4}$, so $\C$-free $3$-graphs can have positive
$\hg{K_4}$-density. Flag computations on few vertices cannot exclude copies of $\hg{K_4}$, although the extremal
construction contains none, and bounds resulting from only excluding $\C$ are not strong enough. In~\cite{bodnar2025turandensityshorttight}, the authors avoid this issue by proving the
result for $\{\hg{K_4},\C\}$-free $3$-graphs, but this yields the Tur\'an density only for $\hg{C_\ell}$ with $\ell\ge 8$ (and with a little extra work for $\ell=7$), leaving
the case $\ell=5$ unresolved. 

Lemma~\ref{lem:link}, due to Graham~\cite{GrahamC5}, supplies what is missing by bounding the $\hg{K_4}$-density. 
It says that for all vertices $a,b$ and every set $W$ in a $\C$-free $3$-graph, the number of pairs $x,y\in W$ for which
$\{a,b,x,y\}$ spans $\hg{K_4}$ is, up to $|W|$, at most the number of pairs for which it induces $\Stwo$ with both edges through $ab$.

Linear constraints derived from this bound are called \emph{$\hg{K_4}$-constraints} (Section~\ref{sec:link}), and we add them to our flag-algebra computations to strengthen the bounds.

\paragraph{Other forbidden families.}
For $\ell\ge8$, $\hg{C_\ell}$ lies in a blow-up of $\C$, and
Theorem~\ref{thm:cycles} follows from Theorem~\ref{thm:sigma} by the blow-up invariance of $\pil$~\cite{BalCleLidmain}
(end of Section~\ref{sec:red}). The tight $7$-cycle admits no homomorphism to $\C$, so it does not lie in a blow-up
of $\C$. For Theorem~\ref{thm:c7} we repeat the proof for the family $\{\hg{K_4},H_5,F_2\}$ of
the three minimal proper homomorphic images of $\hg{C_7}$ (Section~\ref{sec:c7andk4m}) as was done in~\cite{bodnar2025turandensityshorttight}. One of the images is $\hg{K_4}$, so
Lemma~\ref{lem:link} is not needed, and the only new ingredients are two flag-algebra estimates. For Theorem~\ref{thm:k4m} we
partition into three parts instead of two, and as $\hg{K_4}\supseteq \hg[-]{K_4}$ is excluded, no $\hg{K_4}$-constraints are needed
either (Section~\ref{sec:c7andk4m}).

\paragraph{Paper organization.} Section~\ref{sec:frame} sets up the framework, Section~\ref{sec:red} reduces
Theorems~\ref{thm:sigma} and~\ref{thm:pi} to Propositions~\ref{prop:A} and~\ref{prop:B}, Section~\ref{sec:link}
proves Lemma~\ref{lem:link} and derives the $\hg{K_4}$-constraints, and Section~\ref{sec:flags} proves the two propositions and
describes the computations. Section~\ref{sec:c7andk4m} sketches the proofs of
Theorems~\ref{thm:c7} and~\ref{thm:k4m}; the details are in the note \texttt{c7\_k4m.pdf} at
\url{https://lidicky.name/pub/c5pil2/}.

\subsection{Use of AI}

This paper was produced with AI models Claude Opus 5.5 and ChatGPT Sol 6.1 working under the direction of the authors.
The AI models verified and simplified the proof of Theorem~\ref{thm:pi} in Graham's preprint~\cite{GrahamC5}.
With some guidance they then obtained the results of this paper.
This included writing the first draft of the paper, using flag algebras to obtain exact certificates, and the
Lean formalization of the proofs (Section~\ref{sec:status}).
Each certificate was checked in exact rational arithmetic with
a program hand-written by the second author and by independent scripts generated by AI that recompute every constraint from its definition
(Section~\ref{sec:status}).

The authors directed the research, provided some alternate proofs, guided the overall structure of the paper, checked all details and edited the write-up for better human understanding, and wrote parts of the paper themselves.

\section{One framework for both problems}\label{sec:frame}

Let $F$ be either $E$, a single edge ($k=3$ vertices), or $\Stwo$, two edges sharing a pair ($k=4$ vertices;
Figure~\ref{fig:c5}). Copies of $F$ in a $3$-graph $H$ are counted as subgraphs: write $\Lam_F(H)$ for the number of
subgraphs of $H$ isomorphic to $F$, $\deg_F(v)$ for the number of those that contain the vertex $v$, and
$\mathrm{ex}_F(n)$ for $\max_H\Lam_F(H)$, where $H$ ranges over $\C$-free $3$-graphs on $n$ vertices. Thus $\Lam_E(H)=|H|$, and,
since two distinct edges share at most one pair, $\Lam_{\Stwo}(H)=\sum_p\binom{d(p)}2$. Hence
\[
  \co(H)=\sum_p d(p)^2=2\Lam_{\Stwo}(H)+\sum_p d(p)=2\Lam_{\Stwo}(H)+3|H| .
\]
As $3|H|=O(n^3)$, $\binom n2(n-2)^2\sim n^4/2$ and $\binom n4\sim n^4/24$, the two densities of Section~\ref{sec:intro} are
\[
  \pi(\C)=\lim_{n\to\infty}\frac{\mathrm{ex}_E(n)}{\binom n3},\qquad
  \pil(\C)=\frac16\lim_{n\to\infty}\frac{\mathrm{ex}_{\Stwo}(n)}{\binom n4}.
\]

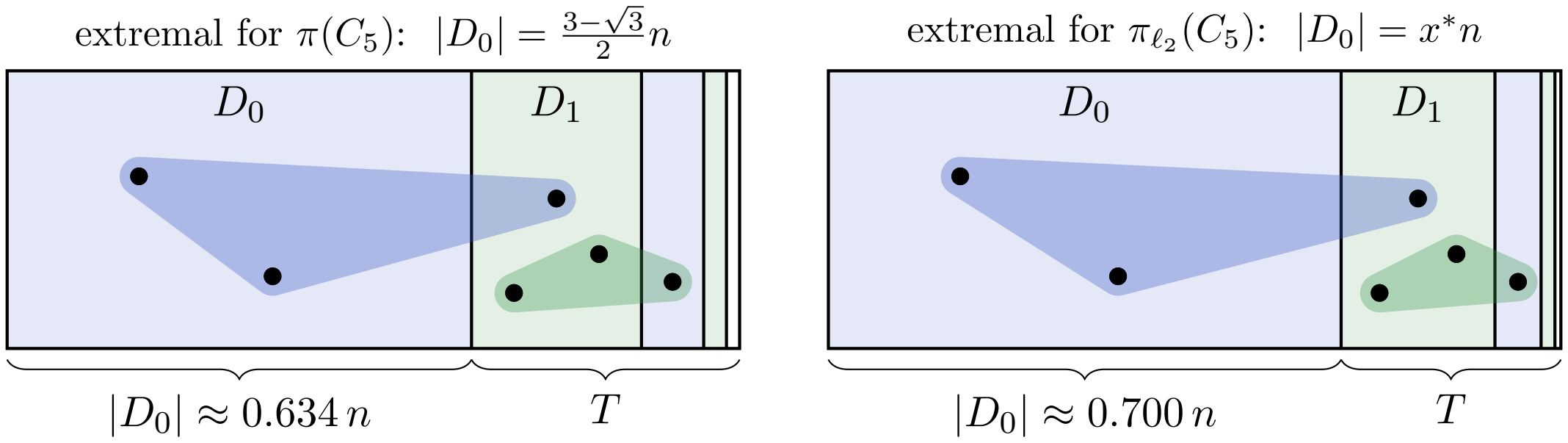
\begin{figure}[ht]
\centering
\newcommand{\constr}[2]{%
  \def\W{6.6}\def\H{2.5}\def\x{#1}
  \pgfmathsetmacro{\a}{\x*\W}                     
  \pgfmathsetmacro{\b}{\a+\x*(\W-\a)}             
  \pgfmathsetmacro{\c}{\b+\x*(\W-\b)}             
  \pgfmathsetmacro{\d}{\c+\x*(\W-\c)}
  \fill[e3!14] (0,0) rectangle (\a,\H);
  \fill[e2!14] (\a,0) rectangle (\b,\H);
  \fill[e3!14] (\b,0) rectangle (\c,\H);
  \fill[e2!14] (\c,0) rectangle (\d,\H);
  \draw[thick] (0,0) rectangle (\W,\H);
  \foreach \p in {\a,\b,\c,\d} \draw[thick] (\p,0) -- (\p,\H);
  \node at (\a/2,\H-0.3) {$D_0$};
  \node at ({(\a+\b)/2},\H-0.3) {$D_1$};
  \node[vtx] (p1) at (0.18*\W,1.55) {}; \node[vtx] (p2) at (0.5*\a+0.3,0.65) {}; \node[vtx] (p3) at ({(\a+\b)/2},1.35) {};
  \hedge[e3]{p1}{p2}{p3}
  \node[vtx] (q1) at ({\a+0.25*(\b-\a)},0.5) {}; \node[vtx] (q2) at ({\a+0.75*(\b-\a)},0.85) {};
  \node[vtx] (q3) at ({(\b+\c)/2},0.6) {};
  \hedge[e2]{q1}{q2}{q3}
  \foreach \p in {p1,p2,p3,q1,q2,q3} \node[vtx] at (\p) {};
  \draw[decorate,decoration={brace,amplitude=5pt,mirror}] (0,-0.1) -- (\a,-0.1)
    node[midway,below=5pt] {$|D_0|\approx\x\, n$};
  \draw[decorate,decoration={brace,amplitude=5pt,mirror}] (\a,-0.1) -- (\W,-0.1)
    node[midway,below=5pt] {$T$};
  \node[font=\small] at (\W/2,\H+0.35) {#2};}
\begin{tikzpicture}
  \begin{scope}\constr{0.634}{extremal for $\pi(\C)$: $\;|D_0|=\frac{3-\sqrt3}2n$}\end{scope}
  \begin{scope}[shift={(7.4,0)}]\constr{0.700}{extremal for $\pil(\C)$: $\;|D_0|=x^*n$}\end{scope}
\end{tikzpicture}
\caption{The construction, drawn to scale for the two problems: the parts $D_0,D_1,\dots$ with $|D_i|\approx x(1-x)^in$
(four shown, shaded alternately; $T=D_1\cup D_2\cup\cdots$), and all triples with two vertices in some $D_i$ and
one in a later part. One edge on
level $0$ (two vertices in $D_0$) and one on level $1$ (two vertices in $D_1$) are shown. The two constructions differ
only in the part size, $x=\frac{3-\sqrt3}2=0.634\ldots$ for edges and $x=x^*=0.700\ldots$ for $\Stwo$.}
\label{fig:construction}
\end{figure}

\paragraph{The construction.}
For $0<x<1$ split an $n$-set into disjoint parts $D_0,D_1,D_2,\dots$ with $|D_i|\approx x(1-x)^in$, and
take as edges all triples $\{a,b,c\}$ with $a,b\in D_i$ and $c\in D_j$ for some $i<j$
(Figure~\ref{fig:construction}). Such an edge \emph{lives on level $i$}. We write $D=D_0$ and $T=D_1\cup D_2\cup\cdots$. The edges on level $0$ are then the triples of
\[
  K(D,T)=\left\{E\in \binom{[n]}{3}:|E\cap D|=2,|E\cap T|=1\right\},
\]
with $|D|\approx xn$, and the edges on the levels $i\ge1$ form the same construction inside $T$.

The following lemma is due to Mubayi and R\"odl~\cite{F32Mubayi} (see also~\cite{bodnar2025turandensityshorttight}).

\begin{lemma}\label{lem:nohom}
For every $\ell\ge4$ not divisible by $3$, there is no homomorphism from $\hg{C_\ell}$ to the construction. In particular,
the construction contains neither $\hg{C_\ell}$ nor any homomorphic image of $\hg{C_\ell}$. \qed
\end{lemma}

With $s=|D|$ and $m=|T|$, in the $3$-graph $K(D,T)$, a pair inside $D$ has codegree $m$, a pair between $D$ and $T$ has codegree
$s-1$, and a pair inside $T$ has codegree $0$. Hence
\[
  \Lam_E(K(D,T))=\binom s2m,\qquad
  \Lam_{\Stwo}(K(D,T))=\binom s2\binom m2+sm\binom{s-1}2,
\]
so $\Lam_F(K(D,T))=(g_F(x)+o(1))\binom nk$, uniformly in $x$, with
\[
  g_E(x)=3x^2(1-x),\qquad g_{\Stwo}(x)=6x^2(1-x^2).
\]
No copy of $F$ uses edges of two levels, and the edges on level $j$ form the top level of the same construction
on $D_j\cup D_{j+1}\cup\cdots$, which has about $(1-x)^jn$ vertices, so
summing the geometric series, the construction has $\Lam_F=\big(g_F(x)/(1-(1-x)^k)+o(1)\big)\binom nk$. Let
\[
  \rho_F=\max_{0<x<1}\frac{g_F(x)}{1-(1-x)^k},
\]
so that $\mathrm{ex}_F(n)\ge(\rho_F-o(1))\binom nk$. Both theorems say that $\lim\mathrm{ex}_F(n)/\binom nk=\rho_F$,
because $\rho_E=2\sqrt3-3$ and $\rho_{\Stwo}=6\pil^*$, as we now check.

For $F=E$, with $\gamma=2\sqrt3-3$,
\[
  \gamma\big(1-(1-x)^3\big)-g_E(x)=\gamma x\big(x-\sqrt3(1-x)\big)^2\ge0,
\]
with equality only at $x=\frac{3-\sqrt3}2=0.634\ldots$; so $\rho_E=2\sqrt3-3$. 

For $F=\Stwo$, $\rho_{\Stwo}=6\pil^*$ by
the definition of $\pil^*$ in Theorem~\ref{thm:sigma}, and the maximizer is the number $x^*=0.700\ldots$ described
there. Indeed, $h(x)=x^2(1-x^2)/(1-(1-x)^4)$ has $h'(x)=-2p(x)/q(x)^2$ with $p(x)=2x^4-7x^3+8x^2-2$ and
$q(x)=(1-(1-x)^4)/x=4-6x+4x^2-x^3>0$. Since $p'(x)=x(8x^2-21x+16)>0$ for $x>0$ (the quadratic has negative
discriminant) and $p(0)=-2<0<1=p(1)$, the polynomial $p$ has exactly one root $x^*$ in $(0,1)$, and $h$ increases
before it and decreases after it.

\begin{figure}[ht]
\centering
\newcommand{\tri}[5]{
  \begin{scope}[shift={#1}]
  \node[#2] (p) at (0,1) {}; \node[#3] (q) at (-0.8,0) {}; \node[#4] (r) at (0.8,0) {};
  #5
  \node[#2] at (p) {}; \node[#3] at (q) {}; \node[#4] at (r) {};
  \end{scope}}
\begin{tikzpicture}[scale=1]
  \tri{(0,0)}{svtx}{svtx}{tvtx}{\hedge[e2]{p}{q}{r}}
  \node[lab,align=center] at (0,-0.75) {cut edge\\[-2pt] $|e\cap S|=2$};
  \tri{(3,0)}{svtx}{svtx}{tvtx}{\nedge[e1]{p}{q}{r}}
  \node[lab,align=center] at (3,-0.75) {missing edge\\[-2pt] non-edge, $|e\cap S|=2$};
  \tri{(6,0)}{svtx}{svtx}{svtx}{\hedge[e1]{p}{q}{r}}
  \node[lab,align=center] at (6,-0.75) {extra edge\\[-2pt] $|e\cap S|=3$};
  \tri{(9,0)}{svtx}{tvtx}{tvtx}{\hedge[e1]{p}{q}{r}}
  \node[lab,align=center] at (9,-0.75) {extra edge\\[-2pt] $|e\cap S|=1$};
  \tri{(12,0)}{tvtx}{tvtx}{tvtx}{\hedge[gray]{p}{q}{r}}
  \node[lab,align=center] at (12,-0.75) {inside $T$\\[-2pt] (recursion)};
\end{tikzpicture}

\vspace{6pt}
\newcommand{\sq}[6]{
  \begin{scope}[shift={#1}]
  \node[#2] (a) at (0,1.2) {}; \node[#3] (b) at (0,-0.2) {};
  \node[#4] (z1) at (-1.2,0.5) {}; \node[#5] (z2) at (1.2,0.5) {};
  #6
  \node[#2] at (a) {}; \node[#3] at (b) {}; \node[#4] at (z1) {}; \node[#5] at (z2) {};
  \end{scope}}
\begin{tikzpicture}[scale=1]
  \sq{(0,0)}{svtx}{svtx}{tvtx}{tvtx}{\hedge[e2]{a}{b}{z1}\hedge[e2]{a}{b}{z2}}
  \node[lab,align=center] at (0,-0.9) {in $K$ and $H$\\ (pair in $S$)};
  \sq{(3.6,0)}{svtx}{tvtx}{svtx}{svtx}{\hedge[e2]{a}{b}{z1}\hedge[e2]{a}{b}{z2}}
  \node[lab,align=center] at (3.6,-0.9) {in $K$ and $H$\\ (pair $S$--$T$)};
  \sq{(7.2,0)}{svtx}{svtx}{tvtx}{tvtx}{\hedge[e2]{a}{b}{z1}\nedge[e1]{a}{b}{z2}}
  \node[lab,align=center] at (7.2,-0.9) {missing $\Stwo$:\\ a triple of $K$ absent};
  \sq{(10.8,0)}{svtx}{svtx}{svtx}{tvtx}{\hedge[e1]{a}{b}{z1}\hedge[e2]{a}{b}{z2}}
  \node[lab,align=center] at (10.8,-0.9) {extra $\Stwo$:\\ has an extra edge};
\end{tikzpicture}
\caption{Top: the five kinds of triples for a partition $V=S\cup T$, with $S$ blue and $T$ orange; the construction has
$S=D$, all triples of the first kind and none of the next three. Bottom: copies of $\Stwo$ relative to the partition.
Lemma~\ref{lem:split} counts the $\Stwo$'s of $H$ as those of $K$, minus the missing ones, plus the extra ones, plus
those inside $T$.}
\label{fig:colours}\label{fig:S2kinds}
\end{figure}
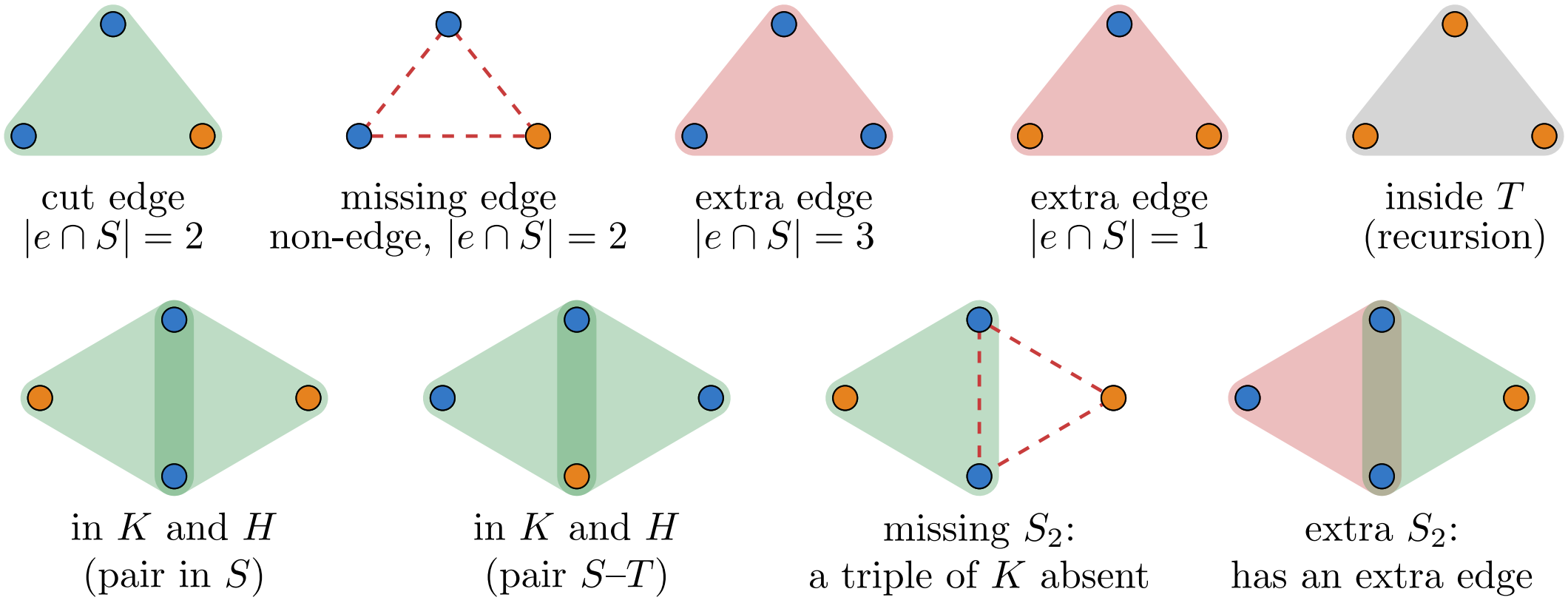

\paragraph{Partitions.}
The proof chooses a partition inside an extremal $3$-graph $H$ and compares it with the top level of the construction.
For $S\subseteq V(H)$ put $T=V(H)\setminus S$, $K=K(S,T)$, and
\[
  \cut_H(S)=|H\cap K|,\qquad \mu(H)=\max_{S\subseteq V(H)}\cut_H(S).
\]
The edges of $H\cap K$ are the \emph{cut edges}, the edges $e$ of $H$ with $|e\cap S|\in\{1,3\}$ are the \emph{extra
edges}, and the edges of $K$ that are not edges of $H$ are the \emph{missing edges} (Figure~\ref{fig:colours});
every edge of $H$ is a cut edge, an extra edge, or lies inside $T$. The set $S$ is \emph{locally maximal} if
$\cut_H(S\triangle\{v\})\le\cut_H(S)$ for every vertex $v$; in particular every $S$ with $\cut_H(S)=\mu(H)$ is locally
maximal. In the figures $S$ is \textcolor{Scol}{blue} and $T$ is \textcolor{Tcol}{orange}. For $F\in\{E,\Stwo\}$ let
\begin{align*}
  B_F&=\text{the set of copies of $F$ in $H$ that contain an extra edge},\\
  M_F&=\text{the set of copies of $F$ in $K$ that contain a missing edge}
\end{align*}
(Figure~\ref{fig:S2kinds}). Thus $B_E$ is the set of extra edges and $M_E$ the set of missing edges. The following
lemma expresses $\Lam_F(H)$ exactly through $K$, the missing and the extra copies of $F$, and $H[T]$.

\begin{lemma}\label{lem:split}
For every $3$-graph $H$, every $S\subseteq V(H)$, and $F\in\{E,\Stwo\}$, with $T$, $K$, $B_F$, $M_F$ as above,
\[
  \Lam_F(H)=\Lam_F(K)-|M_F|+|B_F|+\Lam_F(H[T]).
\]
\end{lemma}

\begin{proof}
We split the copies of $F$ in $H$ according to whether they contain an extra edge; by definition, the copies that
do are exactly the elements of $B_F$. In every copy without an extra edge, each edge is a cut edge or lies
inside $T$, and for $F=\Stwo$ both edges are of the same kind: a cut edge has only one vertex in $T$, so it shares no
pair with an edge inside $T$. Hence the copies of $F$ in $H$ without an extra edge are the copies in $H\cap K$ together
with the copies in $H[T]$, and $\Lam_F(H)=|B_F|+\Lam_F(H\cap K)+\Lam_F(H[T])$. Finally, a copy of $F$ in $K$ lies in
$H\cap K$ unless it contains a missing edge, so $\Lam_F(H\cap K)=\Lam_F(K)-|M_F|$.
\end{proof}

\section{Proofs of Theorems~\ref{thm:sigma}, \ref{thm:pi}  and~\ref{thm:cycles}}\label{sec:red}

In this section, we show how to reduce the proofs of the theorems to two propositions about the top-level cut.
Throughout this section $F\in\{E,\Stwo\}$, $k=|V(F)|$, and all $o(\cdot)$ refer to $n\to\infty$ along a sequence of
$3$-graphs $H_n$ on $n$ vertices. The first proposition says that a $\C$-free $3$-graph with nearly extremal
$\Lam_F$ has a large cut, and the second that for a locally maximal large cut the extra copies of $F$ are, up to
$o(n^k)$, no more than the missing ones.

\begin{proposition}\label{prop:A}
If $H_n$ is $\C$-free $3$-graph with $\Lam_F(H_n)\ge(\rho_F-o(1))\binom nk$, then $\mu(H_n)\ge(\frac25-o(1))\binom n3$.
\end{proposition}

\begin{proposition}\label{prop:B}
Let $H_n$ be $\C$-free $3$-graph with $\Lam_F(H_n)\ge(\rho_F-o(1))\binom nk$ and $\deg_F(u)-\deg_F(v)=o(n^{k-1})$ for all
$u,v$, and let $S_n$ be locally maximal with $\cut(S_n)\ge(\frac25-o(1))\binom n3$. Then
$|B_F|-|M_F|\le o(n^k)$.
\end{proposition}

Both propositions are proved in Section~\ref{sec:flags}. For $F=E$ they are the two estimates in Graham's
proof~\cite{GrahamC5}.

\begin{proof}[Proof of Theorems~\ref{thm:sigma} and~\ref{thm:pi}]
By Section~\ref{sec:frame}, the two theorems say that $L=\lim_{n\to\infty}\mathrm{ex}_F(n)/\binom nk$ equals $\rho_F$,
for $F=\Stwo$ and for $F=E$ respectively.

\medskip
Let $n>k$ and let $H$ be a $\C$-free $3$-graph on $n$ vertices. Each copy of $F$ in $H$ avoids
exactly $n-k$ vertices, so $\sum_v\Lam_F(H-v)=(n-k)\Lam_F(H)$; since $n\binom{n-1}k=(n-k)\binom nk$, the ratio
$\Lam_F(H)/\binom nk$ is the average of $\Lam_F(H-v)/\binom{n-1}k$ over the vertices $v$. Each $H-v$ is $\C$-free, so
$\mathrm{ex}_F(n)/\binom nk$ is nonincreasing in $n$. Hence $L$ exists, and $L\ge\rho_F$ by the construction. In
particular $\mathrm{ex}_F(n)\ge L\binom nk\ge\rho_F\binom nk$ for every $n\ge k$. It remains to show $L\le\rho_F$.

\medskip
For each $n$ let $H_n$ be a $\C$-free $3$-graph on $n$ vertices with $\Lam_F(H_n)=\mathrm{ex}_F(n)$.
Let $u\ne v$ be vertices of $H_n$. Delete $u$ and add a new vertex $u'$, a \emph{clone} of $v$: the edges at $u'$ are the
triples $u'ab$ with $vab\in H_n$ and $u\notin\{a,b\}$, so no edge contains both $u'$ and $v$. The resulting $3$-graph
$H'$ is $\C$-free: since every two vertices of $\C$ lie in a common edge, a copy of $\C$ in $H'$ that is not in $H_n$
contains $u'$ but not $v$, and $v$ in place of $u'$ gives a copy in $H_n$. Replacing $u'$ by $v$ is a bijection from
the copies of $F$ in $H'$ that contain $u'$ but not $v$ to the copies of $F$ in $H_n-u$ that contain $v$, and at most
$O(n^{k-2})$ copies of $F$ contain two given vertices. Hence
\[
  \mathrm{ex}_F(n)\ge\Lam_F(H')\ge\Lam_F(H_n)-\deg_F(u)+\deg_F(v)-O(n^{k-2}),
\]
and $\Lam_F(H_n)=\mathrm{ex}_F(n)$ gives $\deg_F(v)-\deg_F(u)\le O(n^{k-2})$. Exchanging $u$ and $v$, we get
\begin{align}\label{regularity}
    |\deg_F(u)-\deg_F(v)|=O(n^{k-2})=o(n^{k-1})
\end{align} 
for all $u,v$.

\medskip
Let $S$ maximize $\cut_{H_n}(S)$. 
Put $T=V(H_n)\setminus S$, $K=K(S,T)$,
$s=|S|$, $m=|T|$, $x=s/n$ and $y=m/n=1-x$. As $\Lam_F(H_n)=\mathrm{ex}_F(n)\ge\rho_F\binom nk$,
Proposition~\ref{prop:A} gives $\cut(S)=\mu(H_n)\ge(\frac25-o(1))\binom n3$. Together with \eqref{regularity}, this
shows that Proposition~\ref{prop:B} applies to $H_n$ and $S$, and gives $|B_F|-|M_F|\le o(n^k)$. As
$\cut(S)\le|K|=\binom s2m\le\frac12x^2y\,n^3$, also $x^2y\ge\frac2{15}-o(1)$. Since $x,y\le1$, both $x^2$ and $y$ are
at least $x^2y$. So for large $n$ we have $x^2>\frac19$, hence $x>\frac13$ and $y<\frac23$; and
$y\ge\frac2{15}-o(1)$, hence $m\to\infty$. Lemma~\ref{lem:split}, the bound
$|B_F|-|M_F|\le o(n^k)$, and $\Lam_F(H_n[T])\le\mathrm{ex}_F(m)$ 
give
\begin{equation}\label{eq:rec}
  \mathrm{ex}_F(n)\le\Lam_F(K)+\mathrm{ex}_F(m)+o(n^k)=g_F(x)\tbinom nk+\mathrm{ex}_F(m)+o(n^k),
\end{equation}
where the equality is the count of Section~\ref{sec:frame} with $D=S$.

\medskip
By the definition of $\rho_F$, $g_F(x)\le\rho_F\big(1-(1-x)^k\big)=\rho_F(1-y^k)$. Since
$m\to\infty$, $\mathrm{ex}_F(m)=(L+o(1))\binom mk=(Ly^k+o(1))\binom nk$. Dividing~\eqref{eq:rec} by $\binom nk$ and
using $\mathrm{ex}_F(n)\ge L\binom nk$ gives
\[
  L\le\rho_F(1-y^k)+Ly^k+o(1),
\]
As $1-y^k\ge1-\left(\frac23\right)^k>0$, this gives $L\le\rho_F$.
\end{proof}

\begin{proof}[Proof of Theorem~\ref{thm:cycles}]
For $\ell=5$ this is Theorem~\ref{thm:sigma}, and for $\ell=7$ it is Theorem~\ref{thm:c7}, proved in
Section~\ref{sec:c7andk4m}. Let $\ell\ge8$ not be divisible by $3$. The construction contains no copy of $\hg{C_\ell}$ (Lemma~\ref{lem:nohom}),
so $\pil(\hg{C_\ell})\ge\pil^*$. For the upper bound, Bodn\'ar, Le\'on, Liu and Pikhurko~\cite[Claim
2.3]{bodnar2025turandensityshorttight} give a homomorphism from $\hg{C_\ell}$ to $\C$.
Hence $\hg{C_\ell}$ is a
subgraph of the blow-up $\C(t)$ for some $t$, in which every vertex is replaced by $t$ copies and every edge by all
$t^3$ transversal triples. Every $\hg{C_\ell}$-free $3$-graph is therefore $\C(t)$-free, so
$\pil(\hg{C_\ell})\le\pil(\C(t))$, and $\pil(\C(t))=\pil(\C)$ by~\cite[Corollary~1.10]{BalCleLidmain}. Thus
$\pil(\hg{C_\ell})\le\pil(\C)=\pil^*$ by Theorem~\ref{thm:sigma}.
\end{proof}

\begin{table}[ht]
\centering\small
\renewcommand{\arraystretch}{1.1}
\begin{tabular}{p{4.6cm}p{4.9cm}p{5.6cm}}
\toprule
& $\pi(\C)$ & $\pil(\C)$\\
\midrule
counted graph $F$, $k=|V(F)|$ & edge, $k=3$ & $\Stwo$, $k=4$\\
top-level density $g_F(x)$ & $3x^2(1-x)$ & $6x^2(1-x^2)$\\
value $\rho_F=\max\frac{g_F(x)}{1-(1-x)^k}$ & $2\sqrt3-3$ at $x\approx0.634$ & $6\pil^*$ at $x\approx0.700$\\
regularity from cloning & vertex degrees & $\Stwo$-degrees\\
Lemma~\ref{lem:split} & edges & $\Stwo$ copies\\
Claim~\ref{cl:A} (random cut) & edge density at least $0.4641$ & codegree-squared density at least $0.25194$\\
Proposition~\ref{prop:B} objective & extra $-$ missing edges ($3$ vertices) & extra $-$ missing $\Stwo$ ($4$ vertices)\\
scalar step & $g_E\le\rho_E(1-(1-x)^3)$ & $g_{\Stwo}\le\rho_{\Stwo}(1-(1-x)^4)$\\
\bottomrule
\end{tabular}
\caption{The differences between the two proofs; all other steps are word for word the same.}
\label{tab:diff}
\end{table}

\section{Copies of $\hg{K_4}$ and induced $\Stwo$}\label{sec:link}

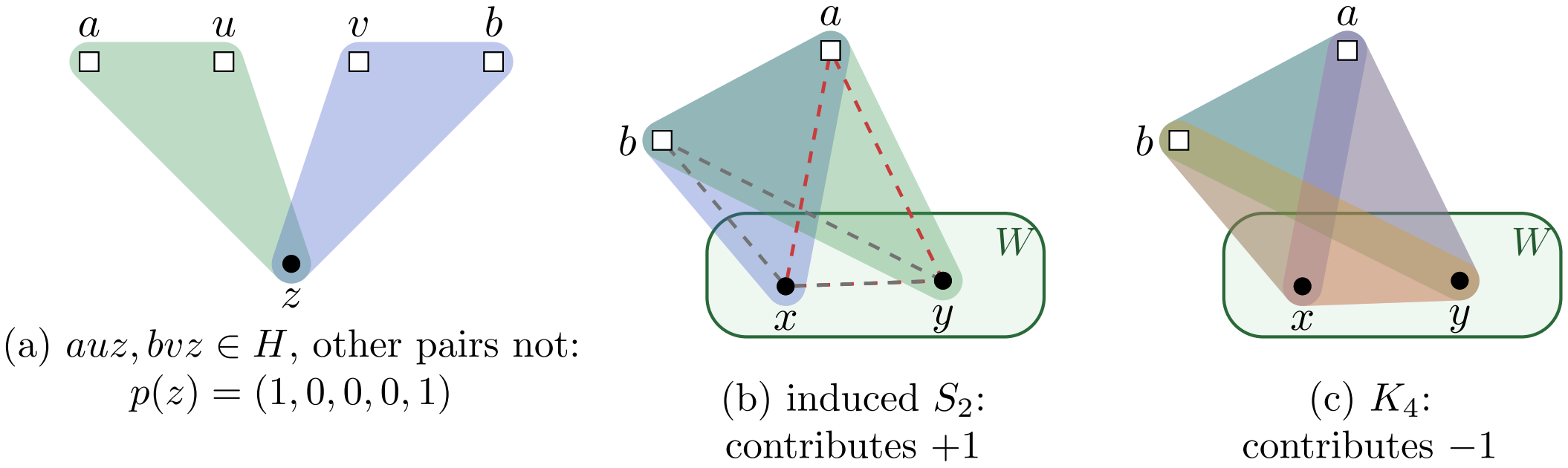
\begin{figure}[ht]
\centering
\tikzset{wset/.style={draw=e2!70!black,fill=e2!8,thick,rounded corners=10pt}}
\newcommand{\pairpanel}[2]{%
  \node[rvtx,label=above:$a$] (a) at (0,2.1) {};
  \node[rvtx,label=left:$b$] (b) at (-1.5,1.3) {};
  \draw[wset] (-1.1,-0.45) rectangle (1.9,0.65);
  \node[font=\small,text=e2!60!black] at (1.65,0.4) {$W$};
  \node[vtx,label=below:$x$] (x) at (-0.4,0.0) {};
  \node[vtx,label=below:$y$] (y) at (1.0,0.05) {};
  #1
  \node[vtx] at (x) {}; \node[vtx] at (y) {}; \node[rvtx] at (a) {}; \node[rvtx] at (b) {};
  \node[lab,align=center] at (0.2,-1.2) {#2};}
\begin{tikzpicture}[scale=1.0]
  \begin{scope}
    \node[rvtx,label=above:$a$] (a) at (0,2) {}; \node[rvtx,label=above:$u$] (u) at (1.2,2) {};
    \node[rvtx,label=above:$v$] (v) at (2.4,2) {}; \node[rvtx,label=above:$b$] (b) at (3.6,2) {};
    \node[vtx,label=below:$z$] (z) at (1.8,0.2) {};
    \hedge[e2]{a}{u}{z}\hedge[e3]{b}{v}{z}
    \foreach \p in {a,u,v,b} \node[rvtx] at (\p) {}; \node[vtx] at (z) {};
    \node[lab,align=center] at (1.8,-0.75) {(a) $auz,bvz\in H$, other pairs not:\\ $p(z)=(1,0,0,0,1)$};
  \end{scope}
  \begin{scope}[shift={(6.6,0)}]
    \pairpanel{\hedge[e3]{a}{b}{x}\hedge[e2]{a}{b}{y}\nedge[e1]{a}{x}{y}\nedge[black!55]{b}{x}{y}}
              {(b) induced $\Stwo$:\\ contributes $+1$}
  \end{scope}
  \begin{scope}[shift={(11.2,0)}]
    \pairpanel{\hedge[e3]{a}{b}{x}\hedge[e2]{a}{b}{y}\hedge[e4]{a}{x}{y}\hedge[e5]{b}{x}{y}}
              {(c) $\hg{K_4}$:\\ contributes $-1$}
  \end{scope}
\end{tikzpicture}
\caption{A $\hg{K_4}$-constraint. (a) The pattern of a vertex records which pairs of the roots $a,b,u,v$ other than $ab$ form an
edge with it; $W$ is the set of vertices whose pattern is allowed. (b), (c) Each ordered pair $x\ne y$ in $W$
contributes $+1$ if $\{a,b,x,y\}$ induces $\Stwo$ with both edges through $ab$, and $-1$ if $\{a,b,x,y\}$ spans
$\hg{K_4}$. By Lemma~\ref{lem:link} the total is at least $-(n-4)$.}
\label{fig:linkrows}
\end{figure}

This section proves Lemma~\ref{lem:link}, motivated in Section~\ref{sec:outline}, and turns
it into the $\hg{K_4}$-constraints used in Section~\ref{sec:flags}. For ease of notation, we use indicator variables. Write $[abx]=\mathbf 1[abx\in H]$ for edges.
For distinct vertices $a,b$ and any vertices $x,y$ let $K_{ab}(x,y)=1$ if $\{a,b,x,y\}$ spans $\hg{K_4}$, 
and $K_{ab}(x,y)=0$ otherwise. Let
\[
  I_{ab}(x,y)=[abx]\,[aby]\,\big(1-[axy]\big)\big(1-[bxy]\big),
\]
so, for $x\ne y$, $I_{ab}(x,y)=1$ says that $\{a,b,x,y\}$
induces $\Stwo$ with both edges through the pair $ab$ (Figure~\ref{fig:linkrows}(b)). For $x=y$ we have $K_{ab}(x,x)=0$
 and $I_{ab}(x,x)=[abx]$. Both quantities are symmetric in $a,b$ and in $x,y$.

We now reformulate a lemma by Graham~\cite{GrahamC5} and bound the number of copies of $\hg{K_4}$ containing $a$ and $b$ by
the number of induced copies of $\Stwo$ with both edges through $ab$.

\begin{lemma}\label{lem:link}
Let $H$ be $\C$-free $3$-graph. For any two distinct vertices $a,b$ and every set $W\subseteq V(H)$,
\[
  \left|\left\{(x,y)\in W^2: K_{ab}(x,y)=1\right\}\right| \le\ \left|\left\{(x,y)\in W^2: x\ne y,\ I_{ab}(x,y)=1\right\}\right|+\left|\left\{x\in W: abx\in H\right\}\right|.
\]
\end{lemma}

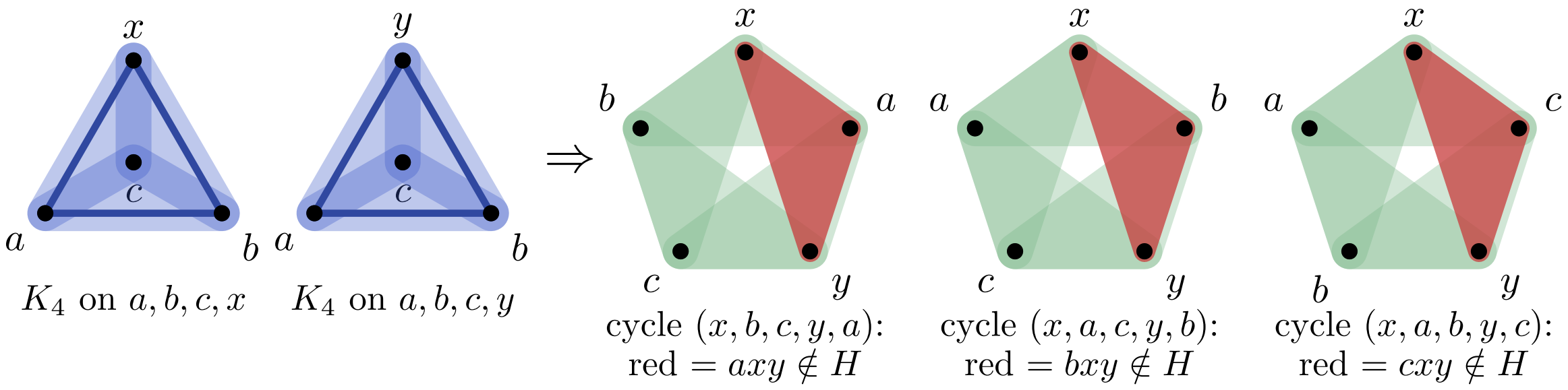
\begin{figure}[ht]
\centering
\newcommand{\kfour}[4]{
  \node[vtx,label=above:$#2$] (o1) at (90:1.25) {};
  \node[vtx,label=below left:$#3$] (o2) at (210:1.25) {};
  \node[vtx,label=below right:$#4$] (o3) at (330:1.25) {};
  \node[vtx,label={[label distance=0pt]below:$#1$}] (ce) at (0,0) {};
  \hedge[e3]{ce}{o1}{o2}\hedge[e3]{ce}{o2}{o3}\hedge[e3]{ce}{o3}{o1}
  \draw[e3!80!black,line width=2pt] (o1.center)--(o2.center)--(o3.center)--cycle;
  \foreach \p in {o1,o2,o3,ce} \node[vtx] at (\p) {};}
\newcommand{\cyc}[6][3]{
  \foreach \l [count=\i from 0] in {#2,#3,#4,#5,#6}
    \node[vtx,label={[label distance=1pt]{90+72*\i}:$\l$}] (q\i) at ({90+72*\i}:1.35) {};
  \foreach \i in {0,...,4} {%
    \pgfmathtruncatemacro{\j}{mod(\i+1,5)}\pgfmathtruncatemacro{\k}{mod(\i+2,5)}%
    \ifnum\i=#1\relax\else\hedge[e2!70]{q\i}{q\j}{q\k}\fi}
  \pgfmathtruncatemacro{\rj}{mod(#1+1,5)}\pgfmathtruncatemacro{\rk}{mod(#1+2,5)}%
  \begin{scope}[transparency group,opacity=0.75]
    \filldraw[e1,line width=6pt,line join=round] (q#1.center)--(q\rj.center)--(q\rk.center)--cycle;
  \end{scope}
  \foreach \i in {0,...,4} \node[vtx] at (q\i) {};}
\begin{tikzpicture}[scale=0.8]
  \begin{scope}
    \kfour{c}{x}{a}{b}
    \node[lab] at (0,-1.7) {$\hg{K_4}$ on $a,b,c,x$};
  \end{scope}
  \begin{scope}[shift={(3.3,0)}]
    \kfour{c}{y}{a}{b}
    \node[lab] at (0,-1.7) {$\hg{K_4}$ on $a,b,c,y$};
  \end{scope}
  \node at (5.35,0) {\Large$\Rightarrow$};
  \begin{scope}[shift={(7.5,0)}]
    \cyc[3]{x}{b}{c}{y}{a}
    \node[lab,align=center] at (0,-2.25) {cycle $(x,b,c,y,a)$:\\[-1pt] red $=axy\notin H$};
  \end{scope}
  \begin{scope}[shift={(11.6,0)}]
    \cyc[3]{x}{a}{c}{y}{b}
    \node[lab,align=center] at (0,-2.25) {cycle $(x,a,c,y,b)$:\\[-1pt] red $=bxy\notin H$};
  \end{scope}
  \begin{scope}[shift={(15.7,0)}]
    \cyc[3]{x}{a}{b}{y}{c}
    \node[lab,align=center] at (0,-2.25) {cycle $(x,a,b,y,c)$:\\[-1pt] red $=cxy\notin H$};
  \end{scope}
\end{tikzpicture}
\caption{Left: two copies of $\hg{K_4}$ sharing the triple $abc$. Right: the green triples are edges of these copies, so
each red triple would complete a tight $5$-cycle. Hence $\{a,b,x,y\}$, $\{a,c,x,y\}$ and $\{b,c,x,y\}$ induce
$\Stwo$; in particular $I_{ab}(x,y)=1$.}
\label{fig:lemma}
\end{figure}

\begin{proof}
Let $G_K$ and $G_I$ be the $2$-graphs on $W$ in which distinct $x,y$ are adjacent if and only if $K_{ab}(x,y)=1$ and
$I_{ab}(x,y)=1$, respectively, write $\deg(x)$ for the degree of $x$ in $G_K$, and let $W_1=\{x\in W: abx\in H\}$.
The lemma says $2|G_K|\le2|G_I|+|W_1|$.

The key observation is that for every two-edge path $xcy$ in $G_K$ we have $xy\in G_I$. Indeed, the five vertices $a,b,c,x,y$
are distinct, since $\{a,b,c,x\}$ and $\{a,b,c,y\}$ span $K_4$s, and $x\neq y$.
If $axy\in H$, then $(x,b,c,y,a)$ is a tight $5$-cycle, and similarly, if $bxy\in H$, then $(x,a,c,y,b)$ is
a tight $5$-cycle (see Figure~\ref{fig:lemma}).
Therefore, $axy\notin H$, $bxy\notin H$.
Since the triples $abx,aby$ are present in the two respective $K_4$s, we conclude that
$I_{ab}(x,y)=1$.

We use induction on $|W|$. If $G_K$ has no edges, there is nothing to prove. Otherwise take an edge $xy$ of $G_K$ and
put $W'=W\setminus\{x,y\}$. Deleting $x$ and $y$ removes $\deg(x)+\deg(y)-1$ edges from $G_K$. It removes at least
$(\deg(x)-1)+(\deg(y)-1)$ edges from $G_I$: for every neighbor $z\ne y$ of $x$ in $G_K$, the path $zxy$ gives
$zy\in G_I$, and for every neighbor $z\ne x$ of $y$, the path $xyz$ gives $xz\in G_I$; the edges of the first kind
contain $y$ but not $x$, and those of the second kind contain $x$ but not $y$, so they are distinct. Finally
$x,y\in W_1$, as $abx,aby\in H$, so $|W_1|$ drops by exactly $2$. The induction hypothesis for $W'$ therefore gives
\[
  2|G_K|\ \le\ 2|G_I[W']|+|W_1|-2+2\big(\deg(x)+\deg(y)-1\big)\ \le\ 2|G_I|+|W_1|.\qedhere
\]
\end{proof}

By the symmetry of $\{a,b,c\}$, also $cxy\notin H$ in this situation (Figure~\ref{fig:lemma}); this case is covered
by the lemma for the pair $a,c$.

\paragraph{The $\hg{K_4}$-constraints.}
To average Lemma~\ref{lem:link} over $a$ and $b$ in a $6$-vertex flag computation, $W$ must be recognizable inside
the sample. We describe it through two further vertices $u,v$: whether $z\in W$ depends on which pairs among
$a,b,u,v$ form an edge with $z$. As the lemma holds for every $W$, this costs nothing, and it gives the semidefinite
program many more valid inequalities than $a,b$ alone would.

Let $a,b,u,v$ be four distinct vertices, the \emph{roots}. Their \emph{root
type} $\tau$ records which of the four triples $abu,abv,auv,buv$ are edges, so there are $2^4=16$ root types. The
\emph{pattern} of a vertex $z\notin\{a,b,u,v\}$ records which pairs of roots other than $ab$ form an edge with $z$:
\[
  p(z)=\big([auz],\ [avz],\ [uvz],\ [buz],\ [bvz]\big)\in\{0,1\}^5
\]
(Figure~\ref{fig:linkrows}(a)). The pair $ab$ is left out because a vertex $z$ with $abz\notin H$ cannot play the role
of $x$ or $y$: both $I_{ab}(x,y)$ and $K_{ab}(x,y)$ vanish unless $abx,aby\in H$. For a set $P\subseteq\{0,1\}^5$ of
allowed patterns put
\[
  W=\{z\notin\{a,b,u,v\}:\ p(z)\in P\}.
\]
Whether $z$ lies in $W$ depends only on the triples formed by $z$ and two roots.

Lemma~\ref{lem:link} for $a,b$ and $W$ gives, as $\left|\{x\in W: abx\in H\}\right|\le|W|$,
\[
  \sum_{\substack{x,y\in W\\ x\ne y}}\big(I_{ab}(x,y)-K_{ab}(x,y)\big)\ \ge\ -|W|\ \ge\ -(n-4):
\]
each ordered pair $x\ne y$ in $W$ counts $+1$ if $\{a,b,x,y\}$ induces $\Stwo$ with both edges through $ab$ and $-1$ if
$\{a,b,x,y\}$ spans $\hg{K_4}$ (Figure~\ref{fig:linkrows}(b),(c)).

Multiply this inequality by $\mathbf 1[\text{type}(a,b,u,v)=\tau]$, sum it over the
$n(n-1)(n-2)(n-3)$ ordered $4$-tuples of distinct roots, and divide by $n(n-1)\cdots(n-5)$. For a uniformly random
ordered $6$-tuple $(a,b,u,v,x,y)$ of distinct vertices, the result reads
\[
  \mathcal R_{\tau,P}(H)\ :=\ \mathbb E\Big[\mathbf 1[\text{type}(a,b,u,v)=\tau]\,\mathbf 1[p(x)\in P]\,\mathbf 1[p(y)\in P]\,
  \big(I_{ab}(x,y)-K_{ab}(x,y)\big)\Big]\ \ge\ -\frac1{n-5}.
\]
The entries depends only on the order of the six sampled vertices and the $3$-graph they induce. Therefore
\[
  \mathcal R_{\tau,P}(H)=\sum_K\mathcal R_{\tau,P}(K)\,\Pr\big(H[Y]\cong K\big),
\]
where $K$ runs over the $6$-vertex $3$-graphs, $Y$ is a uniformly random $6$-subset of $V(H)$, and
$\mathcal R_{\tau,P}(K)$ is the average over the $720$ orderings of $V(K)$. Thus
$\mathcal R_{\tau,P}$ is a linear combination of $6$-vertex $3$-graphs, and letting $n\to\infty$ gives the $\hg{K_4}$-constraints
\begin{align}\label{linkrows}
     \phi(\mathcal R_{\tau,P})\ge0
\end{align}
for every limit $\phi$ of $\C$-free $3$-graphs.
We add the $\hg{K_4}$-constraints in our flag-algebra computations.
When the vertices are colored, as in Section~\ref{sec:B}, the root type and
the pattern may also record the colors of the roots and of $z$; the derivation is unchanged, since
Lemma~\ref{lem:link} holds for every $W$.

The certificates in Section~\ref{sec:B} do not use new inequalities here: every $\hg{K_4}$-constraint
in them is a sum of the constraints $\mathcal R_{\tau,P}$ above, of the following special form, which is the form in which
Graham~\cite{GrahamC5} states them, plus a nonnegative term (see Constraint~\eqref{c:link} in Section~\ref{sec:B}). Suppose that membership in $W$ is decided by $a,u,v$ alone, that is, $P$ consists
of all patterns whose first three entries $([auz],[avz],[uvz])$ (and, in the colored setting, whose color) lie in a
given set, while the last two entries $[buz],[bvz]$ are arbitrary. Let $W_0$ be the set of vertices $z\notin\{a,u,v\}$
whose first three entries (and color) are allowed; it does not depend on $b$, and $W=W_0\setminus\{b\}$.
Fix a root type $\tau$ of $(a,u,v)$ and sum the constraints $\mathcal R_{\tau',P}$ over the root types $\tau'$ of
$(a,b,u,v)$ that agree with $\tau$ on $auv$ and in which $b\in W_0$. There
are at most $16$ such $\tau'$, so the sum
\[
  \mathbb E\Big[\mathbf 1[\text{type}(a,u,v)=\tau]\ \mathbf 1[b,x,y\in W_0]\ \big(I_{ab}(x,y)-K_{ab}(x,y)\big)\Big]\
  \ge\ -\frac{16}{n-5}
\]
is a nonnegative combination of $\hg{K_4}$-constraints, and the limit inequality is implied by those for the $\mathcal R_{\tau',P}$.
In it only $a,u,v$ are roots, and the three vertices $b,x,y$ range over $W_0$; we call these the
\emph{three-variable} $\hg{K_4}$-constraints. These constraints are not needed
for the validity of the method; they come from a small, natural subfamily of the $\hg{K_4}$-constraints (for each of the $16$ root types
there are $2^{32}$ sets $P$, more with colors), and it is this subfamily that the semidefinite programs of
Section~\ref{sec:B} search over.

\section{The flag-algebra bounds}\label{sec:flags}

Each of Propositions~\ref{prop:A} and~\ref{prop:B} follows by compactness from a statement about limits of
$\C$-free $3$-graphs, Claim~\ref{cl:A} and Claim~\ref{cl:B} respectively, and each claim is proved by a flag-algebra
certificate on $6$ vertices that uses the $\hg{K_4}$-constraints of Section~\ref{sec:link}.

We use Razborov's flag algebras~\cite{flagsRaz}: a convergent sequence of $\C$-free $3$-graphs (vertex-colored in
Section~\ref{sec:B}) has a limit $\phi$, a positive homomorphism vanishing on flags that contain $\C$, with
$\phi(\unl{f^{\mathsf T}Qf}{\sigma})\ge0$ for every vector $f$ of $\sigma$-flags and every $Q\succeq0$. All
computations are on $6$ vertices, where there are $835$ uncolored and $40\,547$ colored isomorphism classes of
$\C$-free $3$-graphs. The inequalities below hold for finite $3$-graphs up to $o(1)$, hence exactly in
$\phi$.

The densities in the hypotheses of the propositions are flag expressions: $e$ is the edge density, and, with
$\varepsilon_{xy}$ the edge flag rooted at a pair,
\[
  s_2:=\unl{\varepsilon_{xy}^2}{xy}=\frac{\co(H)}{\binom n2(n-2)^2}+o(1)=\frac{\Lam_{\Stwo}(H)}{6\binom n4}+o(1).
\]
So the hypothesis $\Lam_F\ge(\rho_F-o(1))\binom nk$ gives
$\phi(e)\ge\rho_E>0.4641$ for $F=E$ and $\phi(s_2)\ge\pil^*=0.2519408\ldots>0.25194$ for $F=\Stwo$; the
certificates use only these rational thresholds. Figure~\ref{fig:programs} states the two programs.

\begin{figure}[htbp]
\centering
\small
\renewcommand{\arraystretch}{1.65}
\fbox{\begin{minipage}{0.95\textwidth}
\textbf{Program A} (Claim~\ref{cl:A}; $\C$-free $3$-graphs, uncolored; a positive minimum proves the claim)
\[
\begin{array}{@{}l@{\quad}l@{\qquad}l@{}}
\text{minimize} & \phi\big(N-\tfrac25\,\tfl{vtx}{vtx}{vtx}{e}\big) & (N\text{ of Section~\ref{sec:A}})\\
\text{subject to} & \phi\big(\tfl{vtx}{vtx}{vtx}{e}\big)\ge0.4641 & \text{(a), }F=E\\
 & \phi\Big(\Big\llbracket\big(\rootedge\big)^2\Big\rrbracket\Big)
   =\phi\Big(\tfrac16\stwofl+\tfrac12\fourfl{-45,45,135}+\fourfl{-45,45,135,225}\Big)\ge0.25194
   & \text{(b), }F=\Stwo\\
 & \phi(\mathcal R_{\tau,P})\ge0\quad\text{for the }\hg{K_4}\text{-constraints }\mathcal R_{\tau,P} & \text{(Section~\ref{sec:link})}
\end{array}
\]
\end{minipage}}

\vspace{8pt}
\fbox{\begin{minipage}{0.95\textwidth}
\textbf{Program B} (Claim~\ref{cl:B}; $\C$-free $3$-graphs with vertices in \textcolor{Scol}{$S$} or
\textcolor{Tcol}{$T$}; a maximum $0$ proves the claim)
\[
\begin{array}{@{}l@{\quad}l@{\qquad}l@{}}
\text{maximize} & \phi(\beta_F-\mu_F)
  =\phi\big(\tfl{svtx}{svtx}{svtx}{e}+\tfl{tvtx}{tvtx}{svtx}{e}-\tfl{svtx}{svtx}{tvtx}{n}\big)
  & F=E\text{ (for }\Stwo\text{: Figure~\ref{fig:S2kinds})}\\
\text{subject to} & \tfl{svtx}{tvtx}{sroot}{e}-\tfl{svtx}{svtx}{sroot}{e}\ge0,\qquad
  \tfl{svtx}{svtx}{troot}{e}-\tfl{svtx}{tvtx}{troot}{e}\ge0 & \text{local maximality (\ref{c:loc})}\\
 & \regfl{x}-\regfl{u}=0 & \text{regularity (\ref{c:reg}), }F=E\\
 & \phi\big(\tfl{svtx}{svtx}{tvtx}{e}\big)\ge\tfrac25 & \text{cut (\ref{c:cut})}\\
 & \phi\big(\tfl{vtx}{vtx}{vtx}{e}\big)\ge0.464101615\ \ (F=E),\qquad\phi(s_2)\ge0.25194\ \ (F=\Stwo) & \text{density (\ref{c:den})}\\
 & \phi(\mathcal R)\ge0\quad\text{for the three-variable }\hg{K_4}\text{-constraints }\mathcal R & \text{(\ref{c:link})}
\end{array}
\]
\end{minipage}}
\caption{The two flag-algebra programs, over limits $\phi$ of $\C$-free $3$-graphs on flags with $6$ vertices.
Squares are the labeled vertices (roots), numbered $1$ or $1,2$: a rooted inequality holds for every choice of the
roots, and the program multiplies it by every flag of the same type. In Program~B, $s_2$ is the expression of Program~A
with the vertex colors ignored. Uncolored circles in a colored flag stand for both colors. For $F=\Stwo$ the regularity
constraint is $\Stwo(\{1,a,b,c\})-\Stwo(\{2,a,b,c\})=0$, summed over the flags on $5$ vertices with roots $1,2$. For the
tight $7$-cycle (Section~\ref{sec:c7andk4m}) the programs are the same, with $\C$ replaced by $\{\hg{K_4},H_5,F_2\}$ and
without the $\hg{K_4}$-constraints (and, in Program~B, without the density constraint). }
\label{fig:programs}
\end{figure}

\subsection{Proof of Proposition~\ref{prop:A}}\label{sec:A}

We choose a cut at random from the adjacency pattern of a single edge, and show with flag algebras that its expected number of cut
edges, averaged over the edge, is more than $\frac25\binom n3$.

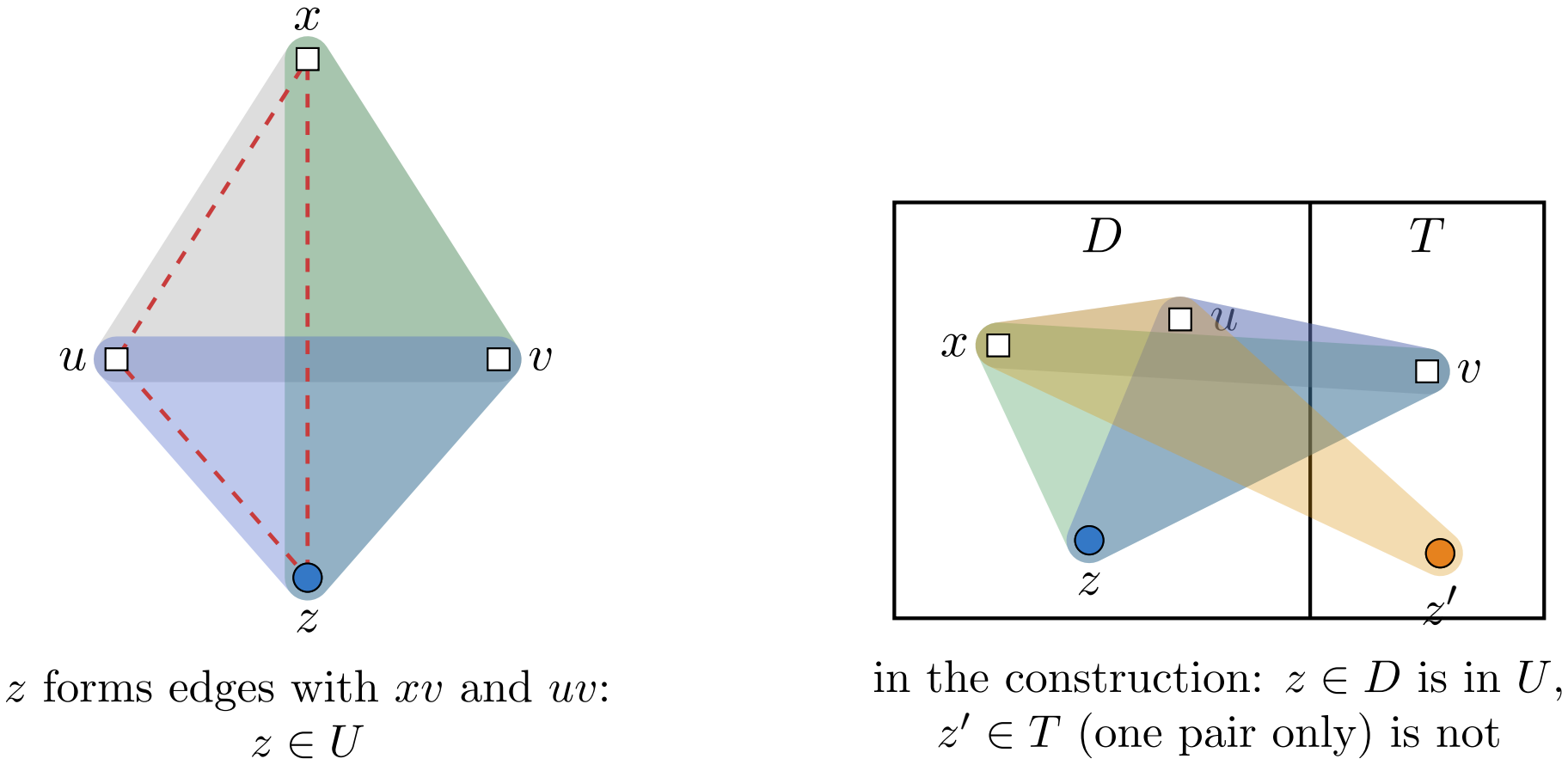
\begin{figure}[ht]
\centering
\begin{tikzpicture}[scale=1.05]
  \node[rvtx,label=above:$x$] (x) at (0,2.2) {};
  \node[rvtx,label=left:$u$] (u) at (-1.4,0) {};
  \node[rvtx,label=right:$v$] (v) at (1.4,0) {};
  \hedge[black!40]{x}{u}{v}
  \node[svtx,label=below:$z$] (z) at (0,-1.6) {};
  \hedge[e2]{x}{v}{z}\hedge[e3]{u}{v}{z}
  \nedge[e1]{x}{u}{z}
  \foreach \p in {x,u,v} \node[rvtx] at (\p) {};
  \node[svtx] at (z) {};
  \node[lab,align=center] at (0,-2.6) {$z$ forms edges with $xv$ and $uv$:\\ $z\in U$};
\end{tikzpicture}
\hspace{1.5cm}
\begin{tikzpicture}[scale=1.0]
  \draw[thick] (0,0) rectangle (5,3.2); \draw[thick] (3.2,0)--(3.2,3.2);
  \node at (1.6,2.95) {$D$}; \node at (4.1,2.95) {$T$};
  \node[rvtx,label=left:$x$] (x) at (0.8,2.1) {};
  \node[rvtx,label=right:$u$] (u) at (2.2,2.3) {};
  \node[rvtx,label=right:$v$] (v) at (4.1,1.9) {};
  \hedge[black!40]{x}{u}{v}
  \node[svtx,label=below:$z$] (z) at (1.5,0.6) {};
  \node[tvtx,label=below:$z'$] (z2) at (4.2,0.5) {};
  \hedge[e2]{x}{v}{z}\hedge[e3]{u}{v}{z}\hedge[e5]{x}{u}{z2}
  \foreach \p in {x,u,v} \node[rvtx] at (\p) {};
  \node[svtx] at (z) {}; \node[tvtx] at (z2) {};
  \node[lab,align=center] at (2.5,-0.7) {in the construction: $z\in D$ is in $U$,\\ $z'\in T$ (one pair only) is not};
\end{tikzpicture}
\caption{The random cut $U$ for a root edge $xuv$ (squares), the same for both problems.}
\label{fig:selector}
\end{figure}

Fix an edge $xuv$. Put each vertex $z\notin\{x,u,v\}$ into a random set $U$ independently, with probability
\[
  q(z)=\begin{cases}1&\text{if $z$ forms an edge with at least two of the pairs $xu,xv,uv$,}\\
  \frac58&\text{if $z$ forms an edge with none of them,}\\ 0&\text{otherwise.}\end{cases}
\]
Let $N(H)$ be the probability that a uniformly random ordered $6$-tuple $(x,u,v,a,b,d)$ of distinct vertices
has $xuv,abd\in H$ and $|\{a,b,d\}\cap U|=2$. By independence, this is the $6$-vertex flag expression
\[
  N(H)=\mathbb E\Big[\mathbf 1[xuv\in H]\,\mathbf 1[abd\in H]\,
  \big(q(a)q(b)(1-q(d))+q(a)(1-q(b))q(d)+(1-q(a))q(b)q(d)\big)\Big],
\]
where the entry is zero when $xuv\notin H$. For a fixed root edge and every outcome of $U$, each edge $abd$
counted has exactly two vertices in $U$, so it is a cut edge of the partition $(U,V(H)\setminus U)$, which extends to
a cut of $H$; there are at most $\mu(H)$ of them among the $\binom{n-3}3$ triples avoiding the roots, so
\begin{equation}\label{eq:sel}
  N(H)\le e(H)\,\frac{\mu(H)}{\binom{n-3}3}.
\end{equation}
In the construction, take a root edge at the top level, labeled so that $x,u\in D$ and $v\in T$. Every $z\in D$
forms edges with $xv,uv$ and every $z'\in T$ only with $xu$, so $U=D\setminus\{x,u\}$ and $N$ counts the cut edges of
$(D,T)$ that avoid the roots (Figure~\ref{fig:selector}).

\begin{claim}\label{cl:A}
Let $\phi$ be a limit of $\C$-free $3$-graphs.
\begin{enumerate}[label=(\alph*),leftmargin=2em]
\item ($F=E$) If $\phi(e)\ge0.4641$, then $\phi(N-\frac25e)\ge10^{-5}$.
\item ($F=\Stwo$) If $\phi(s_2)\ge0.25194$, then $\phi(N-\frac25e)\ge10^{-2}$.
\end{enumerate}
\end{claim}

\begin{proof}[Certificate]
On every $\C$-free $6$-vertex class $K$,
\[
 \big(N-\tfrac25e\big)(K)=c+\sum_j\unl{f_j^{\mathsf T}Q_jf_j}{\sigma_j}(K)+\sum_iy_i\,R_i(K)+(\text{hypothesis rows})(K)+s_K
\]
with $c>0$, $Q_j\succeq0$, and all multipliers and slacks $s_K$ nonnegative. The $R_i$ are $\hg{K_4}$-constraints
$\mathcal R_{\tau,P}$ (Section~\ref{sec:link}) with roots $a,b,u,v$, $\tau$ any of the $16$ root types, and $P$ a single
pattern, a pair of patterns, or all $32$ patterns. The hypothesis rows are $(e-0.4641)\,h$ for the two $3$-vertex
$3$-graphs $h$ in (a), and $s_2-0.25194$ in (b). Applying $\phi$, every term other than $c$ is nonnegative, by the
properties of $\phi$, by the $\hg{K_4}$-constraints, and by the hypothesis; so $\phi(N-\frac25e)\ge c$. For (a) the certificate is
exact with $c\ge1.128\cdot10^{-5}$, and for (b) with $c\ge1.524\cdot10^{-2}$ (Section~\ref{sec:status}).
\end{proof}

\begin{proof}[Proof of Proposition~\ref{prop:A}]
Suppose not. Then there are $\eps>0$ and infinitely many $n$ with $\mu(H_n)<(\frac25-\eps)\binom n3$. A subsequence of
these $H_n$ converges to a limit $\phi$, which satisfies the hypothesis of Claim~\ref{cl:A} by the discussion of $e$
and $s_2$ above. By~\eqref{eq:sel}, $N(H_n)\le(\frac25-\eps)\,e(H_n)\binom n3/\binom{n-3}3$, so
$\phi(N)\le(\frac25-\eps)\phi(e)$ and $\phi(N-\frac25e)\le0$, contradicting Claim~\ref{cl:A}.
\end{proof}

\subsection{Proof of Proposition~\ref{prop:B}}\label{sec:B}

Let $H_n$ and $S_n$ be as in Proposition~\ref{prop:B}. Color $S_n$ blue and $T_n=V(H_n)\setminus S_n$ orange, and let
$\phi$ be the limit of a convergent subsequence of the colored $3$-graphs $(H_n,S_n)$. The flag computation for
Claim~\ref{cl:B} uses the following constraints (Figure~\ref{fig:programs}). By the hypotheses of
Proposition~\ref{prop:B}, each of (\ref{c:loc})--(\ref{c:den}) holds in $H_n$ up to $o(1)$ for every choice of its
roots, after averaging over the remaining vertices; so its product with any flag of the same type on $6$ vertices, unlabeled, is nonnegative in $\phi$ (zero for
(\ref{c:reg})). The $\hg{K_4}$-constraints (\ref{c:link}) hold in $\phi$ by Section~\ref{sec:link}.

\begin{enumerate}[label=(\textsf{\arabic*}),ref=\textsf{\arabic*},leftmargin=2.2em]
\item\label{c:loc} \emph{Local maximality} (root $x$):
 $\pm\mathbf 1[xuv\in H]\big(\mathbf 1[|\{u,v\}\cap S|=1]-\mathbf 1[\{u,v\}\subseteq S]\big)\ge0$, with sign $+$ if and
 only if $x\in S$. Summed over the ordered pairs $u,v$ it is $2(\cut(S)-\cut(S\triangle\{x\}))$, which is nonnegative
 as $S$ is locally maximal.
\item\label{c:reg} \emph{Regularity} (roots $x,u$), $\deg_F(x)-\deg_F(u)=0$:
 \begin{itemize}[leftmargin=1.2em]
 \item $F=E$: $\mathbf 1[xva\in H]-\mathbf 1[uva\in H]=0$, a $4$-vertex expression. Summed over the ordered pairs
 $v,a\notin\{x,u\}$ it is $2(\deg_E(x)-\deg_E(u))$.
 \item $F=\Stwo$: $\Stwo(\{x,a,b,c\})-\Stwo(\{u,a,b,c\})=0$, where $\Stwo(Q)$ is the number of pairs in the $4$-set $Q$
 whose two triples in $Q$ are both edges, that is, the number of copies of $\Stwo$ with vertex set $Q$; a $5$-vertex
 expression. Summed over the $3$-sets $\{a,b,c\}\subseteq V\setminus\{x,u\}$ it is $\deg_{\Stwo}(x)-\deg_{\Stwo}(u)$.
 \end{itemize}
\item\label{c:cut} \emph{Cut density:} $\mathrm{cutedge}-\frac25\ge0$, where $\mathrm{cutedge}$ is the density of cut
 edges.
\item\label{c:den} \emph{Density:} $e-0.464101615\ge0$ for $F=E$; \ $s_2-0.25194\ge0$ for $F=\Stwo$.
\item\label{c:link} \emph{$\hg{K_4}$-constraints} (Section~\ref{sec:link}) in the three-variable form, with root types
 and patterns that record colors: each constraint is given by a root type on $(a,u,v)$ with colors of the roots, and
 $W$ by allowed patterns relative to $a,u,v$ and allowed colors. The certificates use the larger quantity
 $[abx][aby](1-[axy])\ge I_{ab}(x,y)$ in place of $I_{ab}(x,y)$, that is, they add the average of the nonnegative
 term $[abx][aby](1-[axy])[bxy]$ over the same vertices; this only increases the constraint, so it is
 valid as well. For $F=E$ these are the $33$ constraints of the
 published certificate~\cite{GrahamC5}, where they are called link rows; for $F=\Stwo$ the semidefinite program also
 contains $510$ further constraints with any root and vertex colors, but the final certificate uses only $18$ of the
 $33$ published ones.
\end{enumerate}

\begin{claim}\label{cl:B}
Let $\phi$ be as above. Then $\phi(\beta_F-\mu_F)\le0$, where
$\beta_F,\mu_F$ are the densities of $B_F$ and $M_F$: for $F=E$, $\beta_E$ is the sum of the two extra-edge flags and
$\mu_E$ the missing-edge flag of Figure~\ref{fig:colours}, and for $F=\Stwo$, $\beta_{\Stwo}-\mu_{\Stwo}$ is the
$4$-vertex expression $\sum_Q\big(\left|\{\text{extra }\Stwo\text{ in }Q\}\right|-\left|\{\text{missing }\Stwo\text{ in }Q\}\right|\big)\,Q$.
\end{claim}

\begin{proof}[Certificate]
On each of the $40\,547$ colored classes $K$,
\[
  (\beta_F-\mu_F)(K)+\sum_j\unl{f_j^{\mathsf T}Q_jf_j}{\sigma_j}(K)+\sum_i y_i\,a_i(K)\le0,
\]
where $Q_j\succeq0$, the $a_i$ are the products of (\ref{c:loc})--(\ref{c:den}) with flags and the $\hg{K_4}$-constraints
(\ref{c:link}), $y_i\ge0$ for those coming from (\ref{c:loc}) and (\ref{c:cut})--(\ref{c:link}), and $y_i$ is of either
sign for those coming from (\ref{c:reg}). Applying $\phi$, the second and third terms are nonnegative, so
$\phi(\beta_F-\mu_F)\le0$. Both certificates are exact (Section~\ref{sec:status}). The one for $F=\Stwo$ does not
use the density constraint (\ref{c:den}): its multipliers must vanish, since at the construction this constraint is
strict, by $\pil^*-0.25194\approx8\cdot10^{-7}$.
\end{proof}

\begin{proof}[Proof of Proposition~\ref{prop:B}]
Suppose not. Then there are $\xi>0$ and infinitely many $n$ with $|B_F|-|M_F|\ge\xi n^k$. Each copy of $F$ lies in
exactly one $k$-set, so $(\beta_F-\mu_F)(H_n,S_n)=(|B_F|-|M_F|)/\binom nk\ge k!\,\xi$ for these $n$, and a convergent
subsequence of them has a limit $\phi$ with $\phi(\beta_F-\mu_F)\ge k!\,\xi>0$, contradicting Claim~\ref{cl:B}.
\end{proof}

\subsection{The computations}\label{sec:status}

The proof uses eight finite computations: Claims~\ref{cl:A} and~\ref{cl:B}, each for $F=E$ and for $F=\Stwo$, and
the two pairs of analogous claims for $\hg{C_7}$ and for $\{\hg[-]{K_4},\C\}$ (Section~\ref{sec:c7andk4m}). Each has an exact certificate: positive
semidefinite matrices, written as nonnegative rational combinations of $ww^{\mathsf T}$ with integer vectors $w$, and
rational multipliers, such that the identity in the proof of Claim~\ref{cl:A}, or the inequality in the proof of
Claim~\ref{cl:B}, holds on every class. We generated the semidefinite programs with a program written by the second author and solved them with CSDP~\cite{Borchers1999CSDPAC}. The
certificates of Claim~\ref{cl:A} were obtained by rounding the numerical solutions. For Claim~\ref{cl:B} with $F=E$
we use the published certificate of Graham~\cite{GrahamC5}. For Claim~\ref{cl:B} with $F=\Stwo$ the optimum is $0$
and is attained by the construction, so we did careful exact rounding.

Every certificate was checked in exact rational arithmetic with a program written by the second author, and with an
independent reference checker written by Claude that recomputes every row and objective from its definition and
checks that the class lists are complete. The certificates, the input files and the checkers are available at
\url{https://lidicky.name/pub/c5pil2/}, where \texttt{README.md} describes the file formats precisely enough to write
an independent checker, and \texttt{computations.pdf} describes how the certificates were produced and checked.

\paragraph{Formal verification.} All proofs of this paper except the eight flag-algebra computations, including the
details of the arguments sketched in Section~\ref{sec:c7andk4m}, are formalized in Lean~4 with Mathlib, without
\texttt{sorry} and without additional axioms. The eight claims are stated in Lean in the form of the certificates and
enter the five theorems as hypotheses. The formalization and a description of it are available at the URL above.

\paragraph{$\hg{K_4}$-constraints without the partition.} A reader may wonder whether adding the $\hg{K_4}$-constraints to a plain $6$-vertex flag calculation already proves the theorems without using the partition method. While the addition of the constraints improves the bounds, this approach falls short and gives, numerically, $\pil(\C)\le 0.25196757$ (without $\hg{K_4}$-constraints: $0.25310457$) and $\pi(\C)\le 0.46533205$ (without $\hg{K_4}$-constraints:
$0.46828664$).

\section{The tight $7$-cycle and $\{\hg[-]{K_4},\C\}$}\label{sec:c7andk4m}

We sketch the proofs of Theorems~\ref{thm:c7} and~\ref{thm:k4m}. The details, including the precise statements of
the flag-algebra claims, are in the note \texttt{c7\_k4m.pdf} at \url{https://lidicky.name/pub/c5pil2/}.

Let $\mathcal F=\{\hg{K_4},H_5,F_2\}$, with $H_5$ and $F_2$ as in Theorem~\ref{thm:c7}. There are
homomorphisms from $\hg{C_7}$ onto each member $F$ of $\mathcal F$ with fibers of size at most $2$. Composed with
such a homomorphism, a copy of $F$ in the construction would give a homomorphism from $\hg{C_7}$ to the construction,
so the construction is $\mathcal F$-free by Lemma~\ref{lem:nohom}. As the fibers have size at most $2$, $\hg{C_7}$ lies
in the blow-up $F(2)$ for every $F\in\mathcal F$, so every $\hg{C_7}$-free $3$-graph is $F(2)$-free for all
$F\in\mathcal F$, and the blow-up invariance of $\pil$, proved by supersaturation~\cite{ErdosSimonovits} as
in~\cite[Corollary~1.10]{BalCleLidmain} (for a finite family instead of a single $3$-graph), gives
$\pil(\hg{C_7})\le\pil(\mathcal F)$; unlike~\cite{BodnarDengHouLiuZhao2025}, this needs no removal lemma.
Every homomorphic image of $\hg{C_7}$ under a non-injective homomorphism contains a member of $\mathcal F$ (only
vertices at cyclic distance $3$ can be identified, no three vertices are pairwise at distance $3$, and the $28$
resulting quotients are checked directly). Since every member of $\mathcal F$ has fewer than $7$ vertices, a copy of a
member of $\mathcal F$ in a blow-up of an $\mathcal F$-free $3$-graph $H$ would, projected to $H$, give such a
homomorphic image in $H$; so blow-ups, and in particular clones, of $\mathcal F$-free $3$-graphs are $\mathcal F$-free.
So Theorem~\ref{thm:c7} follows from $\pil(\mathcal F)\le\pil^*$, whose proof follows the proof of
Theorem~\ref{thm:sigma} for $\mathcal F$-free $3$-graphs instead of $\C$-free $3$-graphs. Since $\hg{K_4}\in\mathcal F$, there are no
$\hg{K_4}$-constraints in the computations, and the two flag-algebra claims are replaced by their analogues for
$\mathcal F$-free $3$-graphs.

\medskip

Next we describe the ideas for Theorem~\ref{thm:k4m}, which also uses the partition method. 
Let $\mathcal K=\{\hg[-]{K_4},\C\}$. For $\mathcal K$-free $3$-graphs, the balanced iterated blow-up of an edge is one possible extremal construction.
It is $\mathcal K$-free and gives $\pi(\mathcal K)\ge\frac14$ and $\pil(\mathcal K)\ge\frac1{13}$.
Falgas-Ravry and Vaughan~\cite{FRV} observed that the balanced iterated blow-up of
\[
  H_7=\{124,137,156,235,267,346,457,\ 126,134,157,237,245,356,467\},
\]
the union of two edge-disjoint Fano planes, is $\mathcal K$-free and has edge density $\frac14$ as
well. However, it gives only $\pil(\mathcal K)\ge\frac4{57}$, which is less than $\frac1{13}$.
This leaves the iterated blow-up of an edge as the only known extremal construction for $\pil$. 
Since the top level of this construction has three parts instead of two, the partition, which is chosen from the link of an edge, has three parts, and the analogue of Program~B uses vertices of three colors.

The certificates and more details about these two computations are available at the URL given in Section~\ref{sec:status}.

\section*{Acknowledgment}
The authors thank Konstantin Slutsky for guidance on efficient use of AI technology.

Some of the calculations while working on this material were performed on the Alderaan cluster. 
The Alderaan cluster was funded by the National Science Foundation Campus Computing program grant OAC-2019089 and a contribution from the Simons Foundation.
It is operated by the Center for Computational Mathematics, Department of Mathematical and Statistical Sciences, College of Liberal Arts and Sciences at University of Colorado, Denver.

The work of all authors except the third was also partially supported by the MEYS of the Czech Republic under the INTER-EXCELLENCE II program (project No. LUAUS26294).

\bibliographystyle{plainurl}
{\footnotesize\bibliography{refs}}

@article {F32Mubayi,
    AUTHOR = {Mubayi, Dhruv and R\"{o}dl, Vojt\v{e}ch},
     TITLE = {On the {T}ur\'{a}n number of triple systems},
   JOURNAL = {J. Combin. Theory Ser. A},
  FJOURNAL = {Journal of Combinatorial Theory. Series A},
    VOLUME = {100},
      YEAR = {2002},
    NUMBER = {1},
     PAGES = {136--152},
      ISSN = {0097-3165},
   MRCLASS = {05C35},
  MRNUMBER = {1932073},
MRREVIEWER = {Sergei L. Bezrukov},
       DOI = {10.1006/jcta.2002.3284},
       }

@article {RazbarovK43,
    AUTHOR = {Razborov, Alexander A.},
     TITLE = {On 3-hypergraphs with forbidden 4-vertex configurations},
   JOURNAL = {SIAM J. Discrete Math.},
  FJOURNAL = {SIAM Journal on Discrete Mathematics},
    VOLUME = {24},
      YEAR = {2010},
    NUMBER = {3},
     PAGES = {946--963},
      ISSN = {0895-4801},
   MRCLASS = {05C65 (90C22)},
  MRNUMBER = {2680226},
MRREVIEWER = {Peter D. Johnson, Jr.},
       DOI = {10.1137/090747476},
}

@article {flagsRaz,
    AUTHOR = {Razborov, Alexander A.},
     TITLE = {Flag algebras},
   JOURNAL = {J. Symbolic Logic},
  FJOURNAL = {The Journal of Symbolic Logic},
    VOLUME = {72},
      YEAR = {2007},
    NUMBER = {4},
     PAGES = {1239--1282},
      ISSN = {0022-4812},
   MRCLASS = {03C13},
  MRNUMBER = {2371204},
MRREVIEWER = {Manuel Bodirsky},
       DOI = {10.2178/jsl/1203350785},
}

@article{BalCleLidmain,
Author = {Balogh, J\'ozsef and Clemen, Felix Christian and Lidick\'{y}, Bernard},
Title = {Solving {T}ur\'an's Tetrahedron Problem for the $\ell_2$-Norm},
journal={J. London Math. Soc.},
Fjournal={Journal of London Mathematical Society},
volume={106},
number={1},
pages={60--84},
year={2022},
doi={10.1112/jlms.12568}
}

@misc{bodnar2025turandensityshorttight,
      title={The {T}ur\'{a}n density of short tight cycles}, 
      author={Levente Bodn\'ar and Jared Le\'on and Xizhi Liu and Oleg Pikhurko},
      year={2025},
      eprint={2506.03223},
      archivePrefix={arXiv},
      primaryClass={math.CO},
}

@misc{BodnarDengHouLiuZhao2025,
  author={Bodn\'ar, Levente and Deng, Jinghua and Hou, Jianfeng and Liu, Xizhi and Zhao, Hongbin},
  title={Tur\'{a}n density of tight cycles minus one edge in the {$\ell_2$}-norm},
  year={2025},
  eprint={2507.00812},
  archivePrefix={arXiv},
  primaryClass={math.CO},
}

@misc{OlegXizhi,
Author = {Levente Bodn\'ar and Jared Le\'on and Xizhi Liu and Oleg Pikhurko},
Title = {The {T}ur\'an density of the tight 5-cycle minus one edge},
year={2024},
eprint={2412.21011},
      archivePrefix={arXiv},
}

@misc{BernardFlo,
Author = {Bernard Lidick\'y and Connor Mattes and Florian Pfender},
Title = {The Hypergraph {T}ur\'an Densities of Tight Cycles Minus an Edge},
year={2024},
eprint={2409.14257},
      archivePrefix={arXiv},
}

@misc{LPSDPsolver,
      title={Solving Large {SDP}s from Flag Algebra Problems}, 
      author={Bernard Lidick\'y and Jan Volec},
      year={2026},
      eprint={2610.33850},
      archivePrefix={arXiv},
}

@misc{MPSquestions,
  author={Mubayi, Dhruv and Pikhurko, Oleg and Sudakov, Benny},
  title={Hypergraph {T}ur\'an problem: some open questions},
  year={2011},
  note={AIM workshop problem list, \S2.4, Conjecture~7}
}

@article{KLPcycles,
  author={Kam\v{c}ev, Nina and Letzter, Shoham and Pokrovskiy, Alexey},
  title={The {T}ur\'an density of tight cycles in three-uniform hypergraphs},
  journal={Int. Math. Res. Not. IMRN},
  year={2024},
  number={6},
  volume={2024},
  pages={4804--4841},
  doi={10.1093/imrn/rnad177},
  eprint={2209.08134},
  archivePrefix={arXiv},
}

@misc{GrahamC5,
  author={Peter Graham},
  title={The {T}urán density of the tight five-cycle},
  key={hexagon:2611.00770v1},
  howpublished={Hexagon preprint hexagon:2611.00770v1},
  year={2026},
  url={https://hexagonmath.org/2611.00770v1}
}

@incollection{BCLsurvey,
  author={Balogh, J\'ozsef and Clemen, Felix Christian and Lidick\'y, Bernard},
  title={Hypergraph {T}ur\'an problems in $\ell_2$-norm},
  booktitle={Surveys in Combinatorics 2022},
  series={London Math. Soc. Lecture Note Ser.},
  volume={481},
  publisher={Cambridge Univ. Press},
  pages={21--63},
  year={2022},
  doi={10.1017/9781009093927.003}
}

@article{ErdosSimonovits,
  author={Erd\H{o}s, Paul and Simonovits, Mikl\'os},
  title={Supersaturated graphs and hypergraphs},
  journal={Combinatorica},
  volume={3},
  number={2},
  pages={181--192},
  year={1983},
  doi={10.1007/BF02579292}
}

@article{FRV,
  author={Falgas-Ravry, Victor and Vaughan, Emil R.},
  title={Applications of the semi-definite method to the {T}ur\'an density problem for 3-graphs},
  journal={Combin. Probab. Comput.},
  volume={22},
  number={1},
  pages={21--54},
  year={2013},
  doi={10.1017/S0963548312000508}
}

@article{Turan41,
  author={Tur\'an, Paul},
  title={On an extremal problem in graph theory},
  journal={Mat. Fiz. Lapok},
  volume={48},
  year={1941},
  pages={436--452},
  note={In Hungarian}
}

@incollection{Keevash11,
  author={Keevash, Peter},
  title={Hypergraph {T}ur\'an problems},
  booktitle={Surveys in Combinatorics 2011},
  series={London Math. Soc. Lecture Note Ser.},
  volume={392},
  publisher={Cambridge Univ. Press},
  address={Cambridge},
  year={2011},
  pages={83--139}
}

@article{MubayiZhao07,
  author={Mubayi, Dhruv and Zhao, Yi},
  title={Co-degree density of hypergraphs},
  journal={J. Combin. Theory Ser. A},
  volume={114},
  number={6},
  year={2007},
  pages={1118--1132},
  doi={10.1016/j.jcta.2006.11.006}
}

@article{BaloghLuo,
  author={Balogh, J\'ozsef and Luo, Haoran},
  title={Tur\'an density of long tight cycle minus one hyperedge},
  journal={Combinatorica},
  volume={44},
  year={2024},
  pages={949--976},
  doi={10.1007/s00493-024-00099-y}
}

@article {RainbowTri17,
    AUTHOR = {Balogh, J\'ozsef and Hu, Ping and Lidick\'y, Bernard and
              Pfender, Florian and Volec, Jan and Young, Michael},
     TITLE = {Rainbow triangles in three-colored graphs},
   JOURNAL = {J. Combin. Theory Ser. B},
  FJOURNAL = {Journal of Combinatorial Theory. Series B},
    VOLUME = {126},
      YEAR = {2017},
     PAGES = {83--113},
      ISSN = {0095-8956,1096-0902},
   MRCLASS = {05C35 (03C98 05C15 05E15)},
  MRNUMBER = {3667664},
MRREVIEWER = {Yuval\ Filmus},
       DOI = {10.1016/j.jctb.2017.04.002},
       URL = {https://doi.org/10.1016/j.jctb.2017.04.002},
}

@article {4tournaments,
    AUTHOR = {Burke, Dalton and Lidick\'y, Bernard and Pfender, Florian and
              Phillips, Michael},
     TITLE = {Inducibility of four-vertex tournaments},
   JOURNAL = {J. Graph Theory},
  FJOURNAL = {Journal of Graph Theory},
    VOLUME = {113},
      YEAR = {2026},
    NUMBER = {3},
     PAGES = {508--522},
      ISSN = {0364-9024,1097-0118},
   MRCLASS = {05C20 (05C75)},
  MRNUMBER = {5126531},
       DOI = {10.1002/jgt.70075},
       URL = {https://doi.org/10.1002/jgt.70075},
}

@article {5cyclesBerFlo,
    AUTHOR = {Balogh, J\'ozsef and Hu, Ping and Lidick\'y, Bernard and
              Pfender, Florian},
     TITLE = {Maximum density of induced 5-cycle is achieved by an iterated
              blow-up of 5-cycle},
   JOURNAL = {European J. Combin.},
  FJOURNAL = {European Journal of Combinatorics},
    VOLUME = {52},
      YEAR = {2016},
     PAGES = {47--58},
      ISSN = {0195-6698,1095-9971},
   MRCLASS = {05C35 (90C35)},
  MRNUMBER = {3425964},
MRREVIEWER = {Anna\ Torriero},
       DOI = {10.1016/j.ejc.2015.08.006},
       URL = {https://doi.org/10.1016/j.ejc.2015.08.006},
}

@article{C5fractalizer,
  author={Lidick\'y, Bernard and Mattes, Connor and Pfender, Florian},
  title={{$C_5$} is almost a fractalizer},
  journal={J. Graph Theory},
  volume={104},
  number={1},
  year={2023},
  pages={220--244},
  doi={10.1002/jgt.22957}
}

@article{NetGraph,
  author={Blumenthal, Adam and Phillips, Michael},
  title={Inducibility of the net graph},
  journal={Australas. J. Combin.},
  volume={93},
  year={2025},
  pages={290--317},
  url={https://ajc.maths.uq.edu.au/v93.p290}
}

@article{SimilarTriangles,
  author={Balogh, J\'ozsef and Clemen, Felix Christian and Lidick\'y, Bernard},
  title={Maximum number of almost similar triangles in the plane},
  journal={Comput. Geom.},
  volume={105/106},
  year={2022},
  pages={Paper No. 101880},
  doi={10.1016/j.comgeo.2022.101880}
}

@article{Borchers1999CSDPAC,
  title   = {{CSDP}, {A} {C} library for semidefinite programming},
  author  = {Borchers, Brian},
  journal = {Optimization Methods \& Software},
  volume  = {11},
  number  = {1--4},
  pages   = {613--623},
  year    = {1999},
  doi     = {10.1080/10556789908805765}
}

\end{document}